\documentclass[a4paper,12pt]{article}
\usepackage[T1]{fontenc}
\usepackage{lmodern}
\usepackage{CJKutf8}
\DeclareUnicodeCharacter{FF0C}{\begin{CJK}{UTF8}{gbsn}\CJKchar{"FF}{"0C}\end{CJK}}
\usepackage{amsmath,amssymb,amsthm,mathtools}
\usepackage{enumitem,needspace}
\usepackage[top=2.5cm,bottom=2.5cm,left=2.5cm,right=2.5cm]{geometry}
\usepackage[numbers,sort&compress]{natbib}
\renewcommand{\baselinestretch}{1.2}
\usepackage[colorlinks=true,linkcolor=blue,citecolor=blue,urlcolor=blue]{hyperref}
\hypersetup{
  pdftitle={The maximum number of triangles in P\unichar{770}\unichar{8342}-free graphs},
  pdfsubject={Generalized Turán numbers for suspensions of paths. 2020 Mathematics Subject Classification: 05C35},
  pdfkeywords={Generalized Turán number; Suspension of graphs; Extremal graphs; Stability method}
}
\newtheorem{theorem}{Theorem}[section]
\newtheorem{lemma}[theorem]{Lemma}
\newtheorem{corollary}[theorem]{Corollary}
\newtheorem{conjecture}{Conjecture}[section]
\newtheorem{claim}{Claim}[section]

\AddToHook{env/claim/before}{\Needspace{6\baselineskip}}
\newcommand{\ex}{\operatorname{ex}}
\title{The maximum number of triangles in $\widehat{P_k}$-free graphs}
\date{}
\author{%
  Sai Chen\qquad Wei Li\thanks{Corresponding author. E-mail address: liw@nwpu.edu.cn.}\\
  {\normalsize School of Mathematics and Statistics,}\\
  {\normalsize Northwestern Polytechnical University, Xi'an, Shaanxi, 710129, P. R. China.}
}
\begin{document}
\maketitle
\begin{abstract}
Let $P_k$ denote the path on $k$ vertices. Adding a new vertex adjacent to
every vertex of $P_k$ yields the suspension of $P_k$, denoted by $\widehat P_k$.
Mubayi and Mukherjee conjectured that, for each fixed $k\ge 4$,
the maximum number of triangles in an $n$-vertex $\widehat P_k$-free graph
is $\left\lfloor\frac{k-2}{2}\right\rfloor\frac{n^2}{8}+o(n^2)$.
They verified the conjecture for $k=4,5,6$.
For $k=4$, Mukherjee proved that the maximum number of triangles in an $n$-vertex
$\widehat P_4$-free graph is exactly
$\left\lfloor\frac{n^2}{8}\right\rfloor$ for every $n\ge 8$.
Hei et al. subsequently proved that the maximum number of triangles in an $n$-vertex
$\widehat P_5$-free graph is also $\left\lfloor\frac{n^2}{8}\right\rfloor$
for all sufficiently large $n$.
More generally, we determine the exact maximum number of triangles in an $n$-vertex
$\widehat P_k$-free graph for every fixed $k\ge 4$ and all sufficiently large $n$.
Our result implies that the conjecture of Mubayi and Mukherjee holds.
\end{abstract}
{\raggedright\settowidth{\hangindent}{\textbf{Keywords:}\quad}
\noindent\textbf{Keywords:}\quad Generalized Tur\'an number; Suspension of paths;
Triangle.}

\noindent{\em 2020 Mathematics Subject Classification:} 05C35.

\section{Introduction}\label{sec:introduction}

Throughout this paper, all graphs are finite, undirected, and simple.
Let $G$ be a graph with \emph{vertex set} $V(G)$ and \emph{edge set} $E(G)$.
Its \emph{order} is $n(G)=|V(G)|$, and its \emph{size} is $e(G)=|E(G)|$.
Let $t(G)$ denote the \emph{number of triangles} in $G$.
For each $v\in V(G)$, the \emph{neighborhood} $N_G(v)$ consists of all
vertices adjacent to $v$.
The \emph{degree} of $v$ in $G$ is denoted by $d_G(v)$.
When there is no ambiguity, $N(v)$ and $d(v)$ denote the neighborhood
and degree of $v$ in $G$, respectively.
The \emph{maximum degree} of $G$ is $\Delta(G)=\max_{v\in V(G)}d_G(v)$,
and its \emph{minimum degree} is $\delta(G)=\min_{v\in V(G)}d_G(v)$.
For $U\subseteq V(G)$, the \emph{induced subgraph} $G[U]$ has vertex set $U$
and contains precisely those edges of $G$ with both endpoints in $U$.
If $U$ and $V$ are disjoint subsets of $V(G)$, then $e(U,V)$ is the
\emph{number of edges} with one endpoint in $U$ and the other in $V$.

Let $H$ and $F$ be graphs. A graph is called \emph{$F$-free} if it contains no copy of $F$.
The classical \emph{Tur\'an number} $\ex(n,F)$ is the maximum number of edges
in an $n$-vertex $F$-free graph. More generally, the maximum number of copies
of $H$ in an $n$-vertex $F$-free graph is called the \emph{generalized Tur\'an number}
$\ex(n,H,F)$. In particular, $\ex(n,K_2,F)=\ex(n,F)$.
Alon and Shikhelman~\cite{alon2016many} initiated the systematic study of
generalized Tur\'an numbers. Gerbner and Palmer~\cite{gerbnerpalmer2025survey}
subsequently provided a comprehensive survey of generalized Tur\'an problems.
A well-studied case is $H=K_3$, where the aim is to maximize the number of
triangles in an $n$-vertex $F$-free graph. Gy\H{o}ri and Li~\cite{gyori2012odd}
obtained upper and lower bounds on $\ex(n,K_3,C_{2\ell+1})$ for each fixed
$\ell\ge 2$. For $\ell=2$, Lv, He, and Lu~\cite{lv2024triangles}
proved the sharper upper bound
$\ex(n,K_3,C_5)\le\bigl(\frac{1}{2\sqrt{6}}+o(1)\bigr)n^{\frac{3}{2}}$.
For even cycles $C_{2t}$ with $t\in\{2,3,5\}$, Gishboliner and
Shapira~\cite{gishboliner2020generalized} proved that
$\ex(n,K_3,C_{2t})=\Theta \left(n^{1+\frac{1}{t}}\right)$.
Let $P_k$ denote the path on $k$ vertices. For $3\le s<k$,
Luo~\cite{luo2018cliques} proved that
$\ex(n,K_s,P_k)\le\frac{n}{k-1}\binom{k-1}{s}$, with equality precisely
when $k-1$ divides $n$.
Chakraborti and Chen~\cite{chakraborti2024paths} determined the exact value
of $\ex(n,K_s,P_k)$ for the remaining values of $n$ as well.
We state their theorem for $s=3$.

\begin{theorem}\label{thm:triangles-path}
\cite{chakraborti2024paths} Let $k\ge 4$ and $n\ge 1$ be integers, and let $n=q(k-1)+r$ with
$0\le r<k-1$. Then
\[
 \ex(n,K_3,P_k)=q\binom{k-1}{3}+\binom{r}{3},
\]
where $\binom{r}{3}=0$ for $r<3$.
The disjoint union of $q$ copies of $K_{k-1}$ and a clique on the remaining
$r$ vertices attains this value.
\end{theorem}

The \emph{suspension} $\widehat{F}$ of a graph $F$ is obtained by adding a new
vertex adjacent to every vertex of $F$. Alon and Shikhelman~\cite{alon2016many}
determined the asymptotic value of $\ex(n,K_3,H)$ for every fixed graph $H$
of chromatic number at least four. When $H$ has chromatic number three, no
general asymptotic formula for $\ex(n,K_3,H)$ is known. This motivates
studying $\ex(n,K_3,\widehat{F})$ for bipartite graphs $F$, since every such suspension has chromatic number three.
Let $M_k$ denote the matching with $k$ edges. In 2023, Zhu et al.~\cite{zhu2023friendship}
determined $\ex(n,K_3,\widehat{M_k})$ and identified the unique graph attaining
this maximum whenever $k\ge 3$ and $n\ge 4k^3$.
Mubayi and Mukherjee~\cite{mubayi2023suspensions} obtained upper and lower
bounds on $\ex(n,K_3,\widehat{F})$ when $F$ is a path, an even cycle, or a
complete bipartite graph.
For $F=P_k$, they proposed the following conjecture.

\begin{conjecture}\label{conj:mubayi-mukherjee}~\cite{mubayi2023suspensions}
 Let $n \geq k \geq 4$. Then
\[
\operatorname{ex}(n,K_3,\widehat{P}_k)
=
\left\lfloor \frac{k-2}{2} \right\rfloor
\cdot \frac{n^2}{8} + o(n^2).
\]
\end{conjecture}

Mubayi and Mukherjee~\cite{mubayi2023suspensions} proved the asymptotic estimate
in Conjecture~\ref{conj:mubayi-mukherjee} for $k\in\{4,5,6\}$.
For $k=4$, Gerbner~\cite{gerbner2022P4} determined the exact maximum number
of triangles in an $n$-vertex $\widehat{P}_4$-free graph for all sufficiently
large $n$. Mukherjee~\cite{mukherjee2024P4} then extended Gerbner's result
to all $n\ge 8$.

\begin{theorem}\cite{mukherjee2024P4}
 For $n \geq 8$,
$\operatorname{ex}(n,K_3,\widehat{P}_4)
= \left\lfloor \frac{n^2}{8} \right\rfloor$.
\end{theorem}

Hei et al.~\cite{hei2026P5} showed that, for all sufficiently large $n$,
forbidding $\widehat{P}_5$ gives the same maximum number of triangles as
forbidding $\widehat{P}_4$.

\begin{theorem}\cite{hei2026P5} 
  For all sufficiently large $n$,
$\ex(n,K_3,\widehat P_5)=\lfloor \frac{n^2}{8}\rfloor$.
\end{theorem}

We extend the exact results for $k=4$ and $k=5$ by determining
$\ex(n,K_3,\widehat{P}_k)$ for every fixed $k\ge 4$ and all sufficiently
large $n$. To state our main theorem, we first construct an extremal graph $H_n$.
For an integer $k\ge 4$, let $n=2\ell\lfloor k/2\rfloor+r$,
where the quotient $\ell$ is a positive integer and the remainder $r$
satisfies $0\le r<2\lfloor k/2\rfloor$. For $k\ge 8$ and $3\le r<\lfloor k/2\rfloor$, let
$x=\lfloor k/2\rfloor-1-\sqrt{(\lfloor k/2\rfloor-1)(\lfloor k/2\rfloor-r)}$.
Define $j$ as
\begin{equation}\label{eq:def-j}
j=
\begin{cases}
  0, & 4\le k\le 7,\quad 0\le r<\lfloor k/2\rfloor,\\[3pt]
  \lfloor k/2\rfloor, & 4\le k\le 7,\quad \lfloor k/2\rfloor\le r<2\lfloor k/2\rfloor,\\[6pt]
  0, & k\ge 8,\quad r\in\{0,1,2\},\\[3pt]
  2\left\lfloor\dfrac{x+1}{2}\right\rfloor,
    & k\ge 8,\quad 3\le r<\lfloor k/2\rfloor,\quad \lfloor k/2\rfloor \text{ even},\\[3pt]
  \left\lfloor x+\tfrac12\right\rfloor,
    & k\ge 8,\quad 3\le r<\lfloor k/2\rfloor,\quad \lfloor k/2\rfloor \text{ odd},\quad
      3\left\lfloor x+\tfrac12\right\rfloor\le 2\lfloor k/2\rfloor,\\[3pt]
  2\left\lfloor\dfrac{x}{2}\right\rfloor+1,
    & k\ge 8,\quad 3\le r<\lfloor k/2\rfloor,\quad \lfloor k/2\rfloor \text{ odd},\quad
      3\left\lfloor x+\tfrac12\right\rfloor>2\lfloor k/2\rfloor,\\[3pt]
  \lfloor k/2\rfloor, & k\ge 8,\quad \lfloor k/2\rfloor\le r<2\lfloor k/2\rfloor.
\end{cases}
\end{equation}

Partition the $n$ vertices into a set $A$ of size
$\ell\lfloor\frac{k}{2}\rfloor+j$ and a set $B$ of size
$\ell\lfloor\frac{k}{2}\rfloor+r-j$.
For every $a\in A$ and $b\in B$, add the edge $ab$.
We need a triangle-free $j$-regular graph $C$ on $\lfloor k/2\rfloor+j$
vertices. If $\lfloor k/2\rfloor+j=2m$ is even, then
$j\le\lfloor k/2\rfloor$ gives $j\le m$.
The edges of $K_{m,m}$ decompose into $m$ perfect matchings. Retaining $j$
of these matchings gives the required spanning subgraph.
If $\lfloor k/2\rfloor+j$ is odd, the choice of $j$ ensures that $j$ is even
and $3j\le 2\lfloor k/2\rfloor$. Thus $5j\le 2(\lfloor k/2\rfloor+j)$,
and the existence of $C$ follows from
Lemma~\ref{lem:regular-triangle-bound}\ref{itm:regular-triangle-free}.
Add edges within $A$ to form the disjoint union of $\ell-1$ copies of
$K_{\lfloor\frac{k}{2}\rfloor}$ and one copy of $\overline{C}$.
Denote the resulting graph by $H_n$. We now present our main result.

\begin{theorem}\label{thm:main}
For an integer $k\ge 4$ and a sufficiently large integer $n$,
let $r=n \bmod\bigl(2\lfloor k/2\rfloor\bigr)$ and let $j$ be given by~\eqref{eq:def-j}.
Then
\begin{equation}\label{eq:construction-count}
\begin{aligned}
\ex(n,K_3,\widehat P_k)
  &= \frac{\left\lfloor\frac{k}{2}\right\rfloor-1}{8}\,n^2
     + \frac{1}{6}
       \binom{\left\lfloor\frac{k}{2}\right\rfloor-1}{2}\,n \\
  &\quad + \binom{j+1}{3}
     - \frac{\left\lfloor\frac{k}{2}\right\rfloor-1}{8}
       \bigl((r-2j)^2+4j\bigr)
     - \frac{r}{6}
       \binom{\left\lfloor\frac{k}{2}\right\rfloor-1}{2}.
\end{aligned}
\end{equation}
Equality holds when the graph is $H_n$.
\end{theorem}

Theorem~\ref{thm:main} implies Conjecture~\ref{conj:mubayi-mukherjee}
of Mubayi and Mukherjee, which Dou and Peng~\cite{dou2026paths} recently
proved without determining the exact value
of $\ex(n,K_3,\widehat P_k)$.

\begin{corollary}\label{cor:mubayi-mukherjee}
For every fixed integer $k\ge 4$,
\[
 \ex(n,K_3,\widehat P_k)
 =\left\lfloor\frac{k-2}{2}\right\rfloor\frac{n^2}{8}+o(n^2).
\]
\end{corollary}

This paper is organized as follows. In Section~\ref{sec:prelim}, we verify
that $H_n$ is $\widehat P_k$-free and recall known results on
graphs without long paths and on triangle counts in regular graphs.
We also bound the number of triangles in a $\widehat P_k$-free graph
in terms of its number of edges.
In Section~\ref{sec:main-proof}, we apply the Erd\H{o}s--Simonovits
stability theorem to obtain a nearly balanced bipartition and use triangle
counts to show that an extremal graph is the join of an independent set
and a regular $P_k$-free graph. Comparing the possible orders of the
regular part shows that the choice in $H_n$ maximizes the number of
triangles, proving Theorem~\ref{thm:main}.

\section{Preliminaries}\label{sec:prelim}
In this section, we present several key lemmas for the proof of Theorem~\ref{thm:main}.
We begin by verifying that $H_n$ contains no copy of $\widehat P_k$.

\begin{lemma}\label{lem:hn-free}
The graph $H_n$ constructed in Section~\ref{sec:introduction} is $\widehat P_k$-free.
\end{lemma}

\begin{proof}
For $b\in B$, we have $H_n[N(b)]=H_n[A]$. A copy of $P_k$ in this
neighborhood would have to lie in $\overline C$, since each of the other
components has only $\lfloor\frac{k}{2}\rfloor$ vertices.
The graph $\overline C$ has fewer than $k$ vertices unless $k=2j$.
When $k=2j$, the graph $C$ has $2j$ vertices. Fix $v\in V(C)$ and let
$S=N_C(v)$. Since $C$ is $j$-regular, $|S|=j$. Moreover, $S$ is independent,
since an edge in $S$ would form a triangle with $v$. Each vertex in $S$
therefore has all its $j$ neighbors outside $S$. As there are exactly
$2j-j=j$ vertices outside $S$, each vertex in $S$ is adjacent to all of them.
Thus $C\cong K_{j,j}$, and its complement $\overline C$ is the disjoint
union of two copies of $K_j$. In either case, $H_n[N(b)]$ contains no copy of $P_k$.
Each $a\in A$ has exactly $\lfloor\frac{k}{2}\rfloor-1$ neighbors in $A$.
Since $B$ is independent, no two consecutive vertices of a path in $H_n[N(a)]$
can lie in $B$. Such a path therefore has at most $2\lfloor\frac{k}{2}\rfloor-1<k$
vertices, so $H_n[N(a)]$ also contains no copy of $P_k$.
A copy of $\widehat P_k$ would require a copy of $P_k$ in the neighborhood
of its suspension vertex. Hence $H_n$ is $\widehat P_k$-free.
\end{proof}

Each triangle meeting $B$ consists of a vertex of $B$ and an edge of
$H_n[A]$. Since $H_n[A]$ is $\bigl(\lfloor\frac{k}{2}\rfloor-1\bigr)$-regular,
there are $\frac12\bigl(\lfloor\frac{k}{2}\rfloor-1\bigr)|A||B|$
such triangles. The remaining triangles lie in one of the $\ell-1$
cliques or in $\overline C$. Triangles in $\overline C$ correspond to
independent triples in $C$. Each edge of $C$ lies in $n(C)-2$ triples.
Since $C$ is triangle-free, the only triples counted more than once in the
sum over edges are those inducing a copy of $P_3$, each counted twice.
There are $n(C)\binom{j}{2}$ such paths, one for each choice of a middle
vertex and two of its $j$ neighbors. Hence
\[
 t(\overline C)=\binom{n(C)}{3}-(n(C)-2)e(C)+n(C)\binom{j}{2}.
\]
Using $n(C)=\lfloor\frac{k}{2}\rfloor+j$, $e(C)=\frac{j\,n(C)}{2}$,
and the sizes of $A$ and $B$, we obtain
\[
\begin{aligned}
t(H_n)
 &=\frac{\lfloor\frac{k}{2}\rfloor-1}{2}|A||B|
   +(\ell-1)\binom{\lfloor\frac{k}{2}\rfloor}{3}+t(\overline C)\\
  &= \frac{\left\lfloor\frac{k}{2}\right\rfloor-1}{8}\,n^2
     + \frac{1}{6}
       \binom{\left\lfloor\frac{k}{2}\right\rfloor-1}{2}\,n \\
  &\quad + \binom{j+1}{3}
     - \frac{\left\lfloor\frac{k}{2}\right\rfloor-1}{8}
       \bigl((r-2j)^2+4j\bigr)
     - \frac{r}{6}
       \binom{\left\lfloor\frac{k}{2}\right\rfloor-1}{2}.
\end{aligned}
\]

The following theorem of Erd\H{o}s and Gallai~\cite{erdos1959paths} bounds the
number of edges in a $P_k$-free graph.

\begin{theorem}\label{thm:eg}
\cite{erdos1959paths} For every integer $k\geq2$, if $G$ is a $P_k$-free graph
on $n$ vertices, then
\[
 e(G)\leq\frac{k-2}{2}n.
\]
\end{theorem}

In the proof of Theorem~\ref{thm:main}, we use the Erd\H{o}s--Simonovits
stability theorem to show that an $n$-vertex extremal graph differs from
a balanced complete bipartite graph in only $o(n^2)$ edges.
Let $T(n,k)$ denote the complete $k$-partite graph on $n$ vertices in which
each part has size $\left\lfloor\frac{n}{k}\right\rfloor$ or
$\left\lceil\frac{n}{k}\right\rceil$.
For graphs $G$ and $H$ on the same vertex set, the \emph{symmetric difference}
$E(G)\mathbin{\triangle}E(H)$ consists of the edges that belong to exactly
one of the two graphs.

\begin{theorem}\label{lem:stability}
	\cite{simonovits1968stability}
	For $\varepsilon>0$ and any graph $F$ with $\chi(F)\ge 3$,
	there exist $\delta>0$ and an integer $n_0$ such that if $n\ge n_0$
	and $G$ is an $n$-vertex $F$-free graph with
	\[
	e(G)>\operatorname{ex}(n,F)-\delta n^2,
	\]
	then there is a copy $T$ of $T(n,\chi(F)-1)$ on $V(G)$ such that
	$\lvert E(G)\mathbin{\triangle}E(T)\rvert\leq\varepsilon n^2$.
	In other words, we can obtain $T$ from $G$ by adding or deleting
	at most $\varepsilon n^2$ edges in total.
\end{theorem}

We shall also need the following results of Chen et al.~\cite{chen2026regular}
on triangles in regular graphs.

\begin{lemma}\label{lem:regular-triangle-bound}
\begin{enumerate}[label=\textup{(\roman*)},ref=(\roman*),leftmargin=*,nosep]
  \item[]\refstepcounter{enumi}\label{itm:regular-triangle-upper}%
  \hspace*{-\leftmargin}\cite{chen2026regular}\enspace\textup{(\roman{enumi})}\enspace
  Let $G$ be an $n$-vertex $r$-regular graph with $r\ge 1$, and let $q$ and $s$
  be the integers satisfying $n=q(r+1)+s$ and $0\le s<r+1$. Then
  \[
  t(G)\le \frac{nr(r-1)}{6}-\frac{s\bigl((r+1)^2-s^2\bigr)}{6}.
  \]
  For fixed $n$ and $r$, some $n$-vertex $r$-regular graphs attain this
  bound if and only if $r+1+s$ is even or $s$ is an even integer satisfying
  $3s\le 2(r+1)$.
  When $s=0$, equality holds precisely for the disjoint union of $q$ copies
  of $K_{r+1}$. When $s>0$, the graphs attaining equality are precisely the
  disjoint unions of $q-1$ copies of $K_{r+1}$ and $\overline C$, where
  $C$ is a triangle-free $s$-regular graph on $r+1+s$ vertices.
  \item\label{itm:regular-complement}
  For every $n$-vertex $r$-regular graph $G$,
  \[
  t(G)+t(\overline G)=\binom{n}{3}-\frac{nr(n-1-r)}{2}.
  \]
  \item\label{itm:regular-triangle-free}
  For odd $n\ge1$ and even $r\ge0$, a triangle-free $r$-regular graph
  on $n$ vertices exists if and only if $5r\le2n$.
\end{enumerate}
\end{lemma}

The following theorem describes the structure of connected $P_{2l+3}$-free
graphs with minimum degree at least $l$.
For vertex-disjoint graphs $G$ and $H$, their disjoint union $G\cup H$ is
the graph with vertex set $V(G)\cup V(H)$ and edge set $E(G)\cup E(H)$.
Their join $G\vee H$ is obtained from $G\cup H$ by
adding every edge $xy$ with $x\in V(G)$ and $y\in V(H)$.
Let $tK_l$ denote the disjoint union of $t$ copies of $K_l$.
We define $S_{n,l}=K_l\vee\overline{K}_{n-l}$ and $L_{t,l}=K_1\vee(tK_l)$.
We call the vertex of the $K_1$ in $L_{t,l}$ its \emph{center}.
Let $S_{n,l}^{+}$ be the graph obtained from $S_{n,l}$ by
adding one edge between two vertices of $\overline{K}_{n-l}$.

\begin{theorem}\label{thm:nikiforov-yuan}
	\cite{nikiforov2014paths}
	Let $l\ge2$ and $n\ge2l+3$ be integers.
	If $G$ is a connected $n$-vertex $P_{2l+3}$-free graph with
	$\delta(G)\ge l$, then one of the following holds:
	\begin{enumerate}[label=(\roman*),nosep,leftmargin=*]
		\item $G$ is isomorphic to a spanning subgraph of $S^+_{n,l}$.
		\item $n=tl+1$ and $G\cong L_{t,l}$ for some positive integer $t$.
		\item $n=tl+2$ and $G$ is isomorphic to a spanning subgraph of
		$K_1\vee\bigl((t-1)K_l\cup K_{l+1}\bigr)$
		for some positive integer $t$.
		\item $n=(s+t)l+2$ and $G$ is obtained from the disjoint union of
		$L_{s,l}$ and $L_{t,l}$ by adding an edge between their centers,
		for some positive integers $s$ and $t$.
	\end{enumerate}
\end{theorem}

We next present two technical lemmas for the proof of Theorem~\ref{thm:main}.
Dou and Peng~\cite{dou2026paths} also established both results.
A path in $G$ with endpoints $u$ and $v$ is called a $u$--$v$ path.
If $u$ and $v$ lie in the same component of $G$, their distance
$\operatorname{dist}_G(u,v)$ is the minimum number of edges in such a path.

\begin{lemma}\label{lem:dou-peng-path}
	Let $k\ge 4$ and let $G$ be a $P_k$-free graph with vertex partition
	$V(G)=X\cup Y$. Suppose that $X$ is an independent set
	and that every $y\in Y$ satisfies
	$|N(y)\cap X|\le \left\lfloor\frac{k-2}{2}\right\rfloor$ and
	$|N(y)\cap Y|\le \left\lfloor\frac{k-2}{2}\right\rfloor$.
	Then $e(X,Y)+2e(G[Y])\le \left\lfloor\frac{k-2}{2}\right\rfloor |Y|+O(|X|)$.
\end{lemma}

\begin{proof}
	Let $\mathcal C$ consist of all components $C$ of $G[Y]$ for which
	$e(V(C),X)+2e(C)>\left\lfloor\frac{k-2}{2}\right\rfloor n(C)$.
	To bound the order of a component $C\in\mathcal C$, fix a vertex $v\in V(C)$.
	Since $C$ is connected and $P_k$-free, every vertex of $C$ lies within
	distance $k-2$ of $v$. Each vertex has at most
	$\left\lfloor\frac{k-2}{2}\right\rfloor$ neighbors in $C$, so at most
	$\left\lfloor\frac{k-2}{2}\right\rfloor^j$ vertices lie at distance $j$
	from $v$. Summing over $j$ gives
	\[
	n(C)
	=\sum_{j=0}^{k-2}
	\bigl|\{u\in V(C):\operatorname{dist}_C(u,v)=j\}\bigr|
	\le \sum_{j=0}^{k-2}
	\left\lfloor\frac{k-2}{2}\right\rfloor^j
	=O(1).
	\]
	
	For each $C\in\mathcal C$, we have
	$0<e(V(C),X)+2e(C)-\left\lfloor\frac{k-2}{2}\right\rfloor n(C)
	\le e(V(C),X)\le \left\lfloor\frac{k-2}{2}\right\rfloor n(C)=O(1)$.
	For each component $B$ of $G[Y]$ outside $\mathcal C$, we have
	$e(V(B),X)+2e(B)\le \left\lfloor\frac{k-2}{2}\right\rfloor n(B)$
	by the definition of $\mathcal C$. Summing over the components of
	$G[Y]$, we obtain
	\[
	\begin{aligned}
		e(X,Y)+2e(G[Y])
		&=\sum_{C\in\mathcal C}\bigl(e(V(C),X)+2e(C)\bigr)
		+\sum_{B\notin\mathcal C}\bigl(e(V(B),X)+2e(B)\bigr)\\
		&\le \sum_{C\in\mathcal C}
		\left(\left\lfloor\frac{k-2}{2}\right\rfloor n(C)+O(1)\right)
		+\sum_{B\notin\mathcal C}
		\left\lfloor\frac{k-2}{2}\right\rfloor n(B)\\
		&=\left\lfloor\frac{k-2}{2}\right\rfloor |Y|
		+O(|\mathcal C|).
	\end{aligned}
	\]
	It therefore suffices to show that $|\mathcal C|=O(|X|)$.
	For each $C\in\mathcal C$, let
	$N_X(C)=\{x\in X:N(x)\cap V(C)\ne\varnothing\}$.
	We show that, for every nonempty
	$S\subseteq X$, at most $|S|$ components $C\in\mathcal C$ satisfy
	$N_X(C)=S$.
	Fix a nonempty set $S\subseteq X$ of size $s$ and a component
	$C\in\mathcal C$ with $N_X(C)=S$. For $x\in S$, let $\ell$ be the
	maximum length of a path in $G[V(C)\cup\{x\}]$ with $x$ as an endpoint.
	We first prove that
	\begin{equation}\label{eq:rooted-path}
		\ell n(C) \ge 2e(C)+|N(x)\cap V(C)|.
	\end{equation}

Let $A=N(x)\cap V(C)$. We prove \eqref{eq:rooted-path} by induction on
$n(C)$, using only that $C$ is a connected induced subgraph of $G$,
$x\notin V(C)$, and $A\ne\varnothing$. When $n(C)=1$, both sides of
\eqref{eq:rooted-path} equal $1$. Suppose now that $n(C)\ge 2$ and that
\eqref{eq:rooted-path} holds for every connected induced subgraph of $G$
with fewer than $n(C)$ vertices. Since $A\subseteq N(x)$, any path
$v_1\ldots v_{\ell+1}$ in $G[A]$ would extend to a path
$xv_1\ldots v_{\ell+1}$ of length $\ell+1$, contradicting the maximality
of $\ell$. Applying Theorem~\ref{thm:eg} to the $P_{\ell+1}$-free graph
$G[A]$, we obtain $2e(G[A])\le(\ell-1)|A|$. The average degree of $G[A]$
is therefore at most $\ell-1$. Choosing a vertex $y$ of minimum degree
in $G[A]$, we obtain
$d_C(y)\le d_{G[A]}(y)+|V(C)\setminus A|\le \ell-1+n(C)-|A|$.

Let $D$ be a component of $C-y$. Since $C$ is connected, $y$ has a
neighbor in $D$. If $yv_1\ldots v_t$ is a path with
$v_1,\ldots,v_t\in V(D)$, then $xyv_1\ldots v_t$ is a path of length
$t+1$. By the choice of $\ell$, we have $t+1\le\ell$ and hence
$t\le\ell-1$. The induction hypothesis applied to $D$
and $y$ therefore gives
$2e(D)+|N(y)\cap V(D)|\le (\ell-1)n(D)$.
Summing over all components of $C-y$, we obtain
$2e(C)-d_C(y)
=\sum_{D}\bigl(2e(D)+|N(y)\cap V(D)|\bigr)
\le (\ell-1)\bigl(n(C)-1\bigr)$.
Adding the bound on $d_C(y)+|A|$ gives
$2e(C)+|A|
\le (\ell-1)\bigl(n(C)-1\bigr)+n(C)+\ell-1
=\ell n(C)$, as claimed. By the definition of
	$\mathcal C$ and the fact that $N_X(C)=S$, we have
	\[
	\begin{aligned}
		2e(C)+|N(x)\cap V(C)|
		&> \left\lfloor\frac{k-2}{2}\right\rfloor n(C)
		-e\bigl(V(C),S\setminus\{x\}\bigr)\\
		&\ge \left(\left\lfloor\frac{k-2}{2}\right\rfloor-s+1\right)n(C),
	\end{aligned}
	\]
	where the last inequality follows from
	$e(V(C),S\setminus\{x\})\le (s-1)n(C)$.
	Combining this with~\eqref{eq:rooted-path} and using the integrality
	of $\ell$, we conclude that
	\begin{equation}\label{eq:rooted-path-length}
		\ell\ge \left\lfloor\frac{k-2}{2}\right\rfloor-s+2.
	\end{equation}
	
	Suppose that more than $s$ components in $\mathcal C$ have $S$ as their
	neighborhood in $X$. Choose $s+1$ such components $C_0,\ldots,C_s$ and
	label the vertices of $S$ as $x_1,\ldots,x_s$.
	Applying~\eqref{eq:rooted-path-length} with $C=C_0$ and $x=x_1$ gives
	a path $P=x_1u_1\cdots u_a$ with $u_1,\ldots,u_a\in V(C_0)$.
	Applying the same bound with $C=C_s$ and $x=x_s$ gives a path
	$Q=x_sv_1\cdots v_b$ with $v_1,\ldots,v_b\in V(C_s)$.
	The lengths $a$ and $b$ are both at least
	$\left\lfloor\frac{k-2}{2}\right\rfloor-s+2$.
	For each $1\le j<s$, the equality $N_X(C_j)=S$ ensures that $x_j$
	and $x_{j+1}$ each have a neighbor in $C_j$. As $C_j$ is connected,
	there is an $x_j$--$x_{j+1}$ path $R_j$ of length at least two with
	all its internal vertices in $C_j$. We follow $P$ from $u_a$ to $x_1$,
	then $R_1,\ldots,R_{s-1}$ from $x_1$ to $x_s$, and finally $Q$ from
	$x_s$ to $v_b$.
	When $s=1$, we join $P$ directly to $Q$ at $x_1$.
	The concatenation visits no vertex twice, since $C_0,\ldots,C_s$ are
	pairwise disjoint and $x_1,\ldots,x_s$ are distinct.
	The two end paths contribute $a+b$ edges, and each of the $s-1$
	connecting paths contributes at least two. Thus the resulting
	$u_a$--$v_b$ path has length at least
	\[
	2\left(\left\lfloor\frac{k-2}{2}\right\rfloor-s+2\right)+2(s-1)
	=2\left\lfloor\frac{k-2}{2}\right\rfloor+2
	\ge k-1.
	\]
	The first $k-1$ edges of this path form a copy of $P_k$, contradicting
	the assumption that $G$ is $P_k$-free. Thus at most $s$ components
	$C\in\mathcal C$ satisfy $N_X(C)=S$.
	
	Let $\mathcal F$ be a nonempty subfamily of $\mathcal C$, and let
	$X_{\mathcal F}=\bigcup_{C\in\mathcal F}N_X(C)$. We show that for some
	$x\in X_{\mathcal F}$, the number of components in $\mathcal F$
	containing a neighbor of $x$ is bounded in terms of $k$ alone.
	Choose a longest alternating sequence $x_0,C_1,x_1,\ldots,C_q,x_q$
	in which $x_0,\ldots,x_q$ are distinct vertices of $X_{\mathcal F}$,
	$C_1,\ldots,C_q$ are distinct components in $\mathcal F$, and
	$x_{j-1},x_j\in N_X(C_j)$ for each $1\le j\le q$.
	Within each connected component $C_j$, choose a path from a neighbor of
	$x_{j-1}$ to a neighbor of $x_j$. Replacing each $C_j$ in the
	alternating sequence by its chosen path gives a path in $G$, since the
	components are pairwise disjoint and the vertices $x_0,\ldots,x_q$ are
	distinct. This path contains all $q+1$ of these vertices and at least
	one vertex from each of the $q$ components. Since $G$ is $P_k$-free,
	it follows that $2q+1\le k-1$, and hence $2q\le k-2$.
	
	Let $C\in\mathcal F\setminus\{C_1,\ldots,C_q\}$ satisfy $x_0\in N_X(C)$.
	If some $z\in N_X(C)$ lay outside $\{x_0,\ldots,x_q\}$, placing $z,C$
	before $x_0$ would give a longer alternating sequence. Thus
	$N_X(C)=\{x_0\}\cup T$ for some $T\subseteq\{x_1,\ldots,x_q\}$,
	so there are at most $2^q$ possible neighborhoods. For each such
	neighborhood $S$, we have shown that at most $|S|\le q+1$ components
	have $S$ as their neighborhood in $X$. Since the sequence itself contains
	only $q$ components, $x_0$ has neighbors in at most $q+(q+1)2^q=O(1)$
	components of $\mathcal F$.
	
	Begin with $\mathcal F=\mathcal C$. While $\mathcal F$ is nonempty,
	choose $x\in X_{\mathcal F}$ as above and remove all components of
	$\mathcal F$ containing a neighbor of $x$. Each step removes at least
	one component and at most $c_k$, where $c_k$ depends only on $k$.
	After this removal, $x$ has no neighbor in any remaining component
	and hence cannot be chosen again. The family is therefore exhausted
	in at most $|X|$ steps, giving $|\mathcal C|\le c_k|X|$.
	Substituting this bound into the earlier edge estimate yields
	$e(X,Y)+2e(G[Y])\le\left\lfloor\frac{k-2}{2}\right\rfloor|Y|+O(|X|)$,
	as required.
\end{proof}

The proof of Lemma~\ref{lem:dou-peng-edges} uses the following triangle removal theorem.

\begin{theorem}\cite{ruzsa1978}\label{thm:triangle-removal}
	For every $\epsilon>0$, there exists $\delta>0$ such that every
	$n$-vertex graph with fewer than $\delta n^3$ triangles can be made
	triangle-free by deleting at most $\epsilon n^2$ edges.
\end{theorem}

The next lemma bounds the number of triangles in a $\widehat P_k$-free
graph $G$ in terms of $e(G)$. For an edge set $J\subseteq E(G)$ and a
vertex $u\in V(G)$, let
$N_J(u)=\{v\in V(G):uv\in J\}$.

\begin{lemma}\label{lem:dou-peng-edges}
	For each fixed integer $k\ge 4$, every $n$-vertex $\widehat P_k$-free
	graph $G$ satisfies
	\begin{equation}\label{eq:triangle-edge-bound}
		t(G)\le \frac12\left\lfloor\frac{k-2}{2}\right\rfloor e(G)+o(n^2).
	\end{equation}
\end{lemma}

\begin{proof}
	Since $G$ is $\widehat P_k$-free, $G[N(v)]$ is $P_k$-free for every
	$v\in V(G)$. By Theorem~\ref{thm:eg}, $e(G[N(v)])\le \frac{k-2}{2}|N(v)|$
	for every $v\in V(G)$. Summing these inequalities over all vertices gives
	\[
	3t(G)
	=\sum_{v\in V(G)}e(G[N(v)])
	\le \frac{k-2}{2}\sum_{v\in V(G)}|N(v)|
	=(k-2)e(G).
	\]
	Thus $t(G)=O(n^2)=o(n^3)$. By Theorem~\ref{thm:triangle-removal}, there is a set $E\subseteq E(G)$ of $o(n^2)$
	edges such that $G-E$ is triangle-free. 
	In particular, every triangle in $G$ contains an edge of $E$.
	For each $u\in V(G)$, let $B_u$ consist of the vertices in
	$N(u)\setminus N_E(u)$ with at least
	$\left\lfloor\frac{k-2}{2}\right\rfloor+1$ neighbors in $N_E(u)$.
	The edges between $B_u$ and $N_E(u)$ form a bipartite subgraph of
	$G[N(u)]$ and hence a $P_k$-free graph. Summing degrees on the $B_u$ side
	and applying Theorem~\ref{thm:eg} to this subgraph, we obtain
	\[
	\left(\left\lfloor\frac{k-2}{2}\right\rfloor+1\right)|B_u|
	\le e(B_u,N_E(u))
	\le \frac{k-2}{2}\bigl(|B_u|+|N_E(u)|\bigr).
	\]
	
	Since $\left\lfloor\frac{k-2}{2}\right\rfloor+1-\frac{k-2}{2}
	\ge \frac12$, it follows that $|B_u|\le (k-2)|N_E(u)|$. Let
	$F=E\cup\{uv:u\in V(G),\ v\in B_u\}$ and $H=E(G)\setminus F$.
	Summing over $u$ gives $|F|\le |E|+\sum_{u\in V(G)}|B_u|
	\le |E|+(k-2)\sum_{u\in V(G)}|N_E(u)|
	=\bigl(1+2(k-2)\bigr)|E|=o(n^2)$.
	To apply this estimate, observe that every triangle with at least two
	edges in $F$ is counted at a common endpoint of two such edges.
	By Theorem~\ref{thm:eg}, the number of these
	triangles is at most
	\[
	\sum_{v\in V(G)}e(G[N_F(v)])
	\le \frac{k-2}{2}\sum_{v\in V(G)}|N_F(v)|
	=(k-2)|F|=o(n^2).
	\]
	Since every triangle contains an edge of $E$ and $E\subseteq F$,
	each remaining triangle has one edge in $E$ and two edges in $H$.
	Let $\mathcal T$ be the family of these triangles. Then
	$t(G)=|\mathcal T|+o(n^2)$.
	To count the triangles in $\mathcal T$ containing a fixed vertex $v$,
	let $X_v=N_E(v)$ and $Y_v=N_H(v)$. Define $Q_v$ on $X_v\cup Y_v$
	by taking all edges in $H$ between $X_v$ and $Y_v$ and all edges in
	$E$ within $Y_v$. By construction, $X_v$ is independent in $Q_v$.
	Moreover, $Q_v$ is $P_k$-free since it is a subgraph of $G[N(v)]$.
	For each $y\in Y_v$, we have $vy\in H=E(G)\setminus F$, so the
	definition of $F$ implies that $y\notin B_v$ and $v\notin B_y$.
	The definitions of $B_v$ and $B_y$ therefore give
	$|N_{Q_v}(y)\cap X_v|\le |N(y)\cap N_E(v)|
	\le \left\lfloor\frac{k-2}{2}\right\rfloor$ and
	$|N_{Q_v}(y)\cap Y_v|\le |N(v)\cap N_E(y)|
	\le \left\lfloor\frac{k-2}{2}\right\rfloor$.
	Applying Lemma~\ref{lem:dou-peng-path} to $Q_v$, we obtain
	\[
	e_{Q_v}(X_v,Y_v)+2e(Q_v[Y_v])
	\le \left\lfloor\frac{k-2}{2}\right\rfloor |Y_v|+O(|X_v|).
	\]
	
	Consider a triangle $abc\in\mathcal T$ with $ab\in E$. For each
	$v\in\{a,b\}$, the edge opposite $v$ contributes one to
	$e_{Q_v}(X_v,Y_v)$. At $v=c$, the edge $ab$ lies in $Q_c[Y_c]$
	and is counted twice. Conversely, every edge of $Q_v$ forms a
	triangle in $\mathcal T$ with $v$. Summing the preceding inequality
	over $v$ and using $\sum_{v\in V(G)}|Y_v|=2|H|$ and
	$\sum_{v\in V(G)}|X_v|=2|E|$, we obtain
	\[
	\begin{aligned}
		4|\mathcal T|
		&=\sum_{v\in V(G)}
		\bigl(e_{Q_v}(X_v,Y_v)+2e(Q_v[Y_v])\bigr)\\
		&\le 2\left\lfloor\frac{k-2}{2}\right\rfloor |H|+O(|E|)\\
		&\le 2\left\lfloor\frac{k-2}{2}\right\rfloor e(G)+o(n^2).
	\end{aligned}
	\]
	The last inequality uses $|H|\le e(G)$ and $|E|=o(n^2)$.
	Since $t(G)=|\mathcal T|+o(n^2)$, dividing by four yields
	\eqref{eq:triangle-edge-bound}.
\end{proof}

\section{Proof of Theorem~\ref{thm:main}}\label{sec:main-proof}

Before proving Theorem~\ref{thm:main}, we introduce some definitions.
For a graph $G$, fix a partition $V(G)=V_1\cup V_2$.
For $i=1,2$, a triangle is of type $i$ if
two of its vertices lie in $V_i$ and the third lies in $V_{3-i}$.
A triangle is of type $3$ if it lies in $G[V_1]$ or $G[V_2]$.
For each $i\in\{1,2,3\}$, let $T_i(u)$ be the set of type $i$ triangles
that contain $u$ as a vertex, and let $T_i(uv)$ be the set of type $i$
triangles containing the edge $uv$.
Set $t_i(u)=|T_i(u)|$ and $t_i(uv)=|T_i(uv)|$.
The numbers of triangles containing $u$ and $uv$ are thus
$t(u)=t_1(u)+t_2(u)+t_3(u)$ and $t(uv)=t_1(uv)+t_2(uv)+t_3(uv)$,
respectively.
For a vertex set $X\subseteq V(G)$, let $t(X)$ denote the number of
triangles of $G$ having at least one vertex in $X$.
For $i=1,2$, let $N_i(u)=N(u)\cap V_i$ and $d_i(u)=|N_i(u)|$.
When $G$ is $\widehat P_k$-free, $G[N(u)]$ is $P_k$-free, so
Theorem~\ref{thm:eg} gives an upper bound on $t(u)=e(G[N(u)])$.

For fixed $k\ge 4$ and sufficiently large $n$, the calculation following
Lemma~\ref{lem:hn-free} shows that $t(H_n)$ equals the right-hand side
of~\eqref{eq:construction-count} in Theorem~\ref{thm:main}.
Since $H_n$ is $\widehat P_k$-free by Lemma~\ref{lem:hn-free},
we have $\ex(n,K_3,\widehat P_k)\ge t(H_n)$.
To complete the proof of Theorem~\ref{thm:main}, we show in three steps that
every $n$-vertex $\widehat P_k$-free graph contains at most $t(H_n)$ triangles.
\begin{enumerate}[label=\arabic*.,leftmargin=*,nosep]
\item For an extremal graph $G$, Lemma~\ref{lem:dou-peng-edges} and
$t(G)\ge t(H_n)$ give $e(G)\ge \frac{n^2}{4}-o(n^2)$.
By Theorem~\ref{lem:stability}, $G$ differs from a copy of $T(n,2)$ in
$o(n^2)$ edges.
\item We bound $t(G)$ using the degree estimates in
Claims~\ref{clm:normal-components} and~\ref{clm:normal-degrees} and the
triangle estimate in Claim~\ref{clm:exceptional-triangles}.
Comparing this bound with $t(H_n)$, we show in
Claims~\ref{clm:normal-structure} and~\ref{clm:no-exceptions} that one part
is independent and the other induces a $\lfloor(k-2)/2\rfloor$-regular
$P_k$-free graph.
Extremality then forces every edge between the two parts to be present.
\item Once the part sizes are fixed, \eqref{eq:join-count} determines how
many triangles meet the independent part. Lemma~\ref{lem:regular-triangle-bound}\ref{itm:regular-triangle-upper}
bounds the number of triangles inside the regular part, giving the upper
bound~\eqref{eq:exact} on $t(G)$. Claim~\ref{clm:regular-part} determines
the component structure of the regular part, and Claim~\ref{clm:part-interval}
restricts the number of vertices it can contain. In Claim~\ref{clm:optimal-order},
we compare the upper bounds in~\eqref{eq:exact} for the allowed sizes of
the regular part. The largest of these bounds equals $t(H_n)$, so
$t(G)\le t(H_n)$.
\end{enumerate}

\begin{proof}[Proof of Theorem~\ref{thm:main}]
Let $G$ be an $n$-vertex $\widehat P_k$-free graph
with the maximum number of triangles.

\noindent\textit{Step 1. The extremal graph differs from a balanced complete bipartite graph in $o(n^2)$ edges.}
By the construction of $H_n$,
$
N(K_3,G)\ge N(K_3,H_n)
=\frac{\left\lfloor\frac{k-2}{2}\right\rfloor}{8}n^2+o(n^2).
$
Combining this with \eqref{eq:triangle-edge-bound}, we obtain
\[
\frac{\left\lfloor\frac{k-2}{2}\right\rfloor}{2}e(G)
\ge
\frac{\left\lfloor\frac{k-2}{2}\right\rfloor}{8}n^2-o(n^2).
\]
It follows that $e(G)\ge n^2/4-o(n^2)$.
	By Theorem~\ref{lem:stability}, $G$ can be obtained from a complete
	bipartite graph $T$ with parts $V_1$ and $V_2$ by adding and
	removing $o(n^2)$ edges. We choose $T$ so as to minimize the
	number of edges that need to be added and removed in this process.
	In particular, every vertex $v\in V_i$ is adjacent to at least
	$d_i(v)-o(n)$ vertices in $V_{3-i}$ (otherwise, move $v$ to
	$V_{3-i}$). Moreover, we have $|V_i|=n/2+o(n)$, for $i=1,2$.

We may assume
\begin{equation}\label{eq:min-triangles}
	t(x)\ge
	\frac{\left\lfloor\frac{k-2}{2}\right\rfloor}{8}n,
	\qquad \text{for all }x\in V(G).
\end{equation}

Indeed, by the construction of $H_\ell$, we have 
$
t(H_\ell)-t(H_{\ell-1})
=\frac{\left\lfloor\frac{k-2}{2}\right\rfloor}{4}\ell+O(1)\ge \frac{\left\lfloor\frac{k-2}{2}\right\rfloor}{8}\ell+1.
$
We may assume $n\ge n_0+\binom{n_0}{3}+1$.
If there exists a vertex $v_n\in V(G)$ satisfying
$t(v_n)<\left\lfloor\frac{k-2}{2}\right\rfloor n/8$,
set $G_n:=G$ and $G_{n-1}:=G_n-v_n$. Then
$t(G_{n-1})=t(G_n)-t(v_n)
>t(H_n)-\left\lfloor\frac{k-2}{2}\right\rfloor n/8
\ge t(H_{n-1})+1$.
Assume that $G_\ell$ on $\ell$ vertices with
$t(G_\ell)\ge t(H_\ell)+n-\ell$
has been defined for some $\ell\le n-1$.
If there exists a vertex $v_\ell\in V(G_\ell)$ with
$t(v_\ell)<\left\lfloor\frac{k-2}{2}\right\rfloor\ell/8$,
set $G_{\ell-1}:=G_\ell-v_\ell$. Then
$t(G_{\ell-1})>t(H_\ell)+n-\ell
-\left\lfloor\frac{k-2}{2}\right\rfloor\ell/8
\ge t(H_{\ell-1})+n-\ell+1$.
Otherwise, terminate the procedure.
Let $G_m$ be the final graph when the above iteration terminates.
If $m\le n_0$, then we have
\[
\binom{n_0}{3}
\ge \binom m3
\ge t(G_m)
\ge t(H_m)+n-m
\ge n-m
\ge n-n_0
>\binom{n_0}{3},
\]
a contradiction. Therefore, we have a subgraph $G_m$ of sufficiently
large order $m$ with $t(G_m)\ge t(H_m)+n-m$ and
\[
t(x)\ge
\frac{\left\lfloor\frac{k-2}{2}\right\rfloor}{8}m
\qquad\text{for all }x\in V(G_m).
\]
If we can prove that $G_m\cong H_m$, then
\[
t(H_m)+n-m\le t(G_m)\le t(H_m).
\]
Thus we have $n=m$ and $G_m=G$. Therefore, since $m$ is large
enough, we can do the same analysis on $G_m$ as on $G$.
For the remainder of the proof, we denote $G_m$ by $G$.

Since $G$ is $\widehat{P}_k$-free, $G[N(x)]$ is $P_k$-free
for all $x\in V(G)$. Thus
\[
\frac{k-2}{2}d(x)
\ge e(G[N(x)])=t(x)
\ge \frac{\left\lfloor\frac{k-2}{2}\right\rfloor}{8}n,
\]
where the first inequality follows from Theorem~\ref{thm:eg}.
Therefore, we have $d(x)\ge \dfrac{n}{12}$ for all $x\in V(G)$.

\noindent\textit{Step 2. The structure of the parts $V_1$ and $V_2$.}
For $u\in V_i$, let $r(u)=|V_{3-i}|-|N_{3-i}(u)|$ denote the
number of vertices in the other part that are not adjacent to $u$.
Since each missing edge between $V_1$ and $V_2$ is counted twice,
$
\sum_{u\in V(G)}r(u)
=2\bigl(|V_1||V_2|-e(V_1,V_2)\bigr)=o(n^2).
$
Define
\[
A=\left\{u\in V(G):
r(u)\le \sqrt n\left(\sum_{v\in V(G)}r(v)\right)^{1/4}\right\}.
\]
Let $B=V(G)\setminus A$. For $i=1,2$, set $A_i=A\cap V_i$
and $B_i=B\cap V_i$.
By the definition of $A$, every $u\in A$ satisfies
$
r(u)\le \sqrt n\left(\sum_{v\in V(G)}r(v)\right)^{1/4}=o(n),
$
where the last equality follows from $\sum_{v\in V(G)}r(v)=o(n^2)$.
By the definition of $B$, we obtain
\[
|B|\sqrt n\left(\sum_{v\in V(G)}r(v)\right)^{1/4}
\le \sum_{u\in B}r(u)
\le \sum_{v\in V(G)}r(v).
\]
Dividing by $\sqrt n\left(\sum_{v\in V(G)}r(v)\right)^{1/4}$,
we obtain
\[
|B|\le
\frac{\left(\sum_{v\in V(G)}r(v)\right)^{3/4}}{\sqrt n}
=o(n).
\]
Consequently, $|A_i|=|V_i|-o(n)$ for $i=1,2$.
Moreover, the choice of $T$ and the bound $d(u)\ge n/12$ imply
that $|N_{3-i}(u)|=\Omega(n)$ for every $u\in B_i$.

\begin{claim}\label{clm:normal-components}
	Every vertex in $V_i$ is adjacent to at most
	$\left\lfloor\frac{k-2}{2}\right\rfloor$ vertices in $A_i$.
	Moreover, $G[A_i]$ is $P_k$-free.
\end{claim}

\begin{proof}
	Assume otherwise. Without loss of generality, let $u\in V_1$
	have $\left\lfloor\frac{k-2}{2}\right\rfloor+1$ neighbors in $A_1$.
	Since $|N_2(u)|=\Omega(n)$ and each vertex in $A_1$ has at least
	$|N_2(u)|-o(n)$ neighbors in $N_2(u)$, these
	$\left\lfloor\frac{k-2}{2}\right\rfloor+1$ vertices have
	$|N_2(u)|-o(n)=\Omega(n)$ common neighbors in $N_2(u)$.
	Thus $G[N(u)]$ contains a copy of
	$K_{\left\lfloor\frac{k-2}{2}\right\rfloor+1,\,
		\left\lfloor\frac{k-2}{2}\right\rfloor+2}$,
	and hence a $P_k$, since
	$k\le 2\left\lfloor\frac{k-2}{2}\right\rfloor+3$.
	This yields a copy of $\widehat P_k$ with center $u$ in $G$,
	a contradiction.
Suppose that $G[A_i]$ contains a path $u_1\cdots u_k$.
Each $u_j$ has only $o(n)$ nonneighbors in $V_{3-i}$, where $j \in \{1,\dots, k\}$.
Since $k$ is fixed, we have
\[
\left|V_{3-i}\cap\bigcap_{j=1}^{k}N(u_j)\right|
\ge |V_{3-i}|-\sum_{j=1}^{k}r(u_j)
=|V_{3-i}|-o(n)>0.
\]
Thus there exists vertex $v\in V_{3-i}$ is adjacent to every vertex
of the path $u_1\cdots u_k$. Together with $v$, it gives a copy of
$\widehat P_k$ with center $v$, a contradiction.
Therefore, $G[A_i]$ is $P_k$-free.
\end{proof}

By Claim~\ref{clm:normal-components}, every vertex in $B_i$
is adjacent to at most $\left\lfloor\frac{k-2}{2}\right\rfloor$
vertices of $A_i$.
Since $|B_i|=o(n)$, only $o(n)$ vertices of $A_i$
have a neighbor in $B_i$.
Moreover, $G[A_i]$ is $P_k$-free and has bounded maximum degree,
so each of its components has bounded order.
The components containing these vertices therefore have
$o(n)$ vertices in total.
Move all vertices of these components from $A_i$ to $B_i$.
Since only $o(n)$ vertices are moved, we still have $|B_i|=o(n)$.
Furthermore, $e(A_i,B_i)=0$ and
$\Delta(G[A_i])\le\left\lfloor\frac{k-2}{2}\right\rfloor$,
for $i=1,2$.

\begin{claim}\label{clm:normal-degrees}
	$\Delta(G[A_1])+\Delta(G[A_2])
	=\left\lfloor\frac{k-2}{2}\right\rfloor$.
\end{claim}

\begin{proof}
	We first show that
	$\Delta(G[A_1])+\Delta(G[A_2])
	\ge\left\lfloor\frac{k-2}{2}\right\rfloor$.
	Since $|B|=o(n)$, Theorem~\ref{thm:eg} gives
	$t(B)\le\frac{k-2}{2}n|B|=o(n^2)$.
	By Claim~\ref{clm:normal-components}, each $G[A_i]$ has bounded
	maximum degree and hence contains only $O(n)$ triangles.
	Every remaining triangle uses an edge of $G[A_i]$
	and a vertex of $A_{3-i}$ for some $i\in\{1,2\}$.
	Therefore,
	$
	t(G)\le |A_2|e(A_1)+|A_1|e(A_2)+o(n^2).
	$
	Combining this with
	$t(G)\ge t(H_n)
	=\frac18\left\lfloor\frac{k-2}{2}\right\rfloor n^2+O(n)$,
	we obtain
\begin{equation}\label{eq:internal-edge-lower}
	|A_2|e(A_1)+|A_1|e(A_2)
	\ge \frac18\left\lfloor\frac{k-2}{2}\right\rfloor n^2-o(n^2).
\end{equation}
Dividing both sides of \eqref{eq:internal-edge-lower} by
$|A_1||A_2|/2=n^2/8+o(n^2)$ and combining
$\frac{2e(A_i)}{|A_i|}\le\Delta(G[A_i])$, we obtain
\begin{equation}\label{eq:average-degree-lower}
	\left\lfloor\frac{k-2}{2}\right\rfloor-o(1)
	\le \frac{2e(A_1)}{|A_1|}
	+\frac{2e(A_2)}{|A_2|}
	\le \Delta(G[A_1])+\Delta(G[A_2]).
\end{equation}
	
We now show that
$\Delta(G[A_1])+\Delta(G[A_2])
\le\left\lfloor\frac{k-2}{2}\right\rfloor$.
It suffices to prove that
\begin{equation}\label{eq:average-degree-a1-upper}
	\frac{2e(A_1)}{|A_1|}
	\le \left\lfloor\frac{k-2}{2}\right\rfloor
	-\Delta(G[A_2])+o(1).
\end{equation}
By symmetry, we also obtain
\begin{equation}\label{eq:average-degree-a2-upper}
	\frac{2e(A_2)}{|A_2|}
	\le \left\lfloor\frac{k-2}{2}\right\rfloor
	-\Delta(G[A_1])+o(1).
\end{equation}
Adding \eqref{eq:average-degree-a1-upper} and
\eqref{eq:average-degree-a2-upper}, and combining
\eqref{eq:average-degree-lower}, we obtain
\begin{equation}\label{eq:degree-sum-comparison}
	\begin{aligned}
		\Delta(G[A_1])+\Delta(G[A_2])
		&\le 2\left\lfloor\frac{k-2}{2}\right\rfloor
		-\left(\frac{2e(A_1)}{|A_1|}
		+\frac{2e(A_2)}{|A_2|}\right)+o(1)\\
		&\le \left\lfloor\frac{k-2}{2}\right\rfloor+o(1).
	\end{aligned}
\end{equation}

This gives
$\Delta(G[A_1])+\Delta(G[A_2])
\le\left\lfloor\frac{k-2}{2}\right\rfloor$
for sufficiently large $n$.
We now prove the inequlity \eqref{eq:average-degree-a1-upper}.
Let $p=\Delta(G[A_2])$.
If $p=0$, this follows from Claim~\ref{clm:normal-components}.
Suppose $p\ge1$, and choose $u\in A_2$ with neighbors
$x_1,\ldots,x_p$ in $A_2$.
Let
\[
D=A_1\cap N(u)\cap\bigcap_{j=1}^{p}N(x_j).
\]
Since each of $u,x_1,\ldots,x_p$ is adjacent to all but $o(n)$
vertices of $A_1$, we have $|D|=|A_1|-o(n)$.
Suppose that $G[D]$ contains $p+1$ pairwise vertex-disjoint paths
$Q_1,\ldots,Q_{p+1}$, each of order
$\left\lfloor\frac{k-2}{2}\right\rfloor-p+2$.
Joining them through $x_1,\ldots,x_p$ gives the path
$Q_1x_1Q_2x_2\cdots x_pQ_{p+1}$ in $G[N(u)]$.
Since $1\le p\le\left\lfloor\frac{k-2}{2}\right\rfloor$,
its order satisfies
\[
p+(p+1)\left(\left\lfloor\frac{k-2}{2}\right\rfloor-p+2\right)
\ge 2\left\lfloor\frac{k-2}{2}\right\rfloor+3
\ge k.
\]
This yields a copy of $\widehat P_k$ with center $u$ in $G$,
a contradiction.

Now，suppose that $G[D]$ does not contain $p+1$ pairwise vertex-disjoint
paths, each of order $\left\lfloor\frac{k-2}{2}\right\rfloor-p+2$.
Choose a maximal family $P$ of such pairwise vertex-disjoint paths
in $G[D]$. Delete their vertices from $D$, and let $W$ be
the remaining vertex set.
The family contains at most $p$ paths, each of bounded order,
so $|D\setminus W|=O(1)$.
Since $|A_1\setminus D|=o(n)$, we have
\[
|A_1\setminus W|
=|A_1\setminus D|+|D\setminus W|
=o(n)+O(1)=o(n).
\]
By the maximality of the chosen family $P$, $G[W]$ is
$P_{\left\lfloor\frac{k-2}{2}\right\rfloor-p+2}$-free.
Applying Theorem~\ref{thm:eg} and using
$\Delta(G[A_1])\le\left\lfloor\frac{k-2}{2}\right\rfloor$,
we obtain
By Theorem~\ref{thm:eg},
\[
2e(W)\le
\left(\left\lfloor\frac{k-2}{2}\right\rfloor-p\right)|W|.
\]
Since $\Delta(G[A_1])\le\left\lfloor\frac{k-2}{2}\right\rfloor$,
at most $\left\lfloor\frac{k-2}{2}\right\rfloor|A_1\setminus W|$
edges of $G[A_1]$ have an endpoint in $A_1\setminus W$.
Therefore,
\[
\begin{aligned}
	2e(A_1)
	&=2e(W)+2e(W,A_1\setminus W)+2e(A_1\setminus W)\\
	&\le
	\left(\left\lfloor\frac{k-2}{2}\right\rfloor-p\right)|W|
	+2\left\lfloor\frac{k-2}{2}\right\rfloor|A_1\setminus W|\\
	&=
	\left(\left\lfloor\frac{k-2}{2}\right\rfloor-p\right)|A_1|
	+\left(\left\lfloor\frac{k-2}{2}\right\rfloor+p\right)
	|A_1\setminus W|\\
	&=
	\left(\left\lfloor\frac{k-2}{2}\right\rfloor-p\right)|A_1|
	+o(n),
\end{aligned}
\]
where the last equality follows from $|A_1\setminus W|=o(n)$
and $p\le\left\lfloor\frac{k-2}{2}\right\rfloor$.
Dividing both sides by $|A_1|$ and using
$|A_1|=n/2+o(n)$ and $p=\Delta(G[A_2])$, we obtain
\[
\frac{2e(A_1)}{|A_1|}
\le \left\lfloor\frac{k-2}{2}\right\rfloor
-\Delta(G[A_2])+o(1),
\]
which proves \eqref{eq:average-degree-a1-upper}.

The corresponding bound for $G[A_2]$ follows by symmetry.
Combining the two bounds with \eqref{eq:average-degree-lower},
we obtain
\begin{equation}\label{eq:maximum-degree-upper}
	\begin{aligned}
		&\Delta(G[A_1])+\Delta(G[A_2])\\
		&\qquad\le
		2\left\lfloor\frac{k-2}{2}\right\rfloor
		-\frac{2e(A_1)}{|A_1|}
		-\frac{2e(A_2)}{|A_2|}+o(1)\\
		&\qquad\le
		\left\lfloor\frac{k-2}{2}\right\rfloor+o(1).
	\end{aligned}
\end{equation}
By integrality~\eqref{eq:maximum-degree-upper}, the sum is at most
$\left\lfloor\frac{k-2}{2}\right\rfloor$
for sufficiently large $n$.
Together with \eqref{eq:average-degree-lower}, this proves the claim.
\end{proof}

We next estimate the number of triangles containing at least
one vertex of $B_j$, where $j\in\{1,2\}$.

\begin{claim}\label{clm:exceptional-triangles}
	For distinct $i\in\{1,2\}$, we have
	\begin{equation}\label{eq:str-interface-charge}
		t(B_i)\le
		\frac12\left\lfloor\frac{k-2}{2}\right\rfloor e(A_{3-i},B_i)
		+O(|B_i||B|).
	\end{equation}
\end{claim}

\begin{proof}
	By symmetry, it suffices to prove the claim for $i=1$.
	We first note that $e(A_1,B_1)=0$ implies
	\[
	t(B_1)=\sum_{u\in B_1}
	\left(t_2(u)+\frac12t_1(u)+\frac13t_3(u)\right).
	\]
To prove \eqref{eq:str-interface-charge} for $i=1$,
it suffices to show that every $u\in B_1$ satisfies
\begin{equation}\label{eq:str-exceptional-vertex}
	t_2(u)+\frac12t_1(u)+\frac13t_3(u)
	\le \frac12\left\lfloor\frac{k-2}{2}\right\rfloor
	|N_2(u)\cap A_2|+O(|B|).
\end{equation}
If inequlity~ \eqref{eq:str-exceptional-vertex} is established,
summing it over $u\in B_1$ yields
\eqref{eq:str-interface-charge} for $i=1$, since
$\sum_{u\in B_1}|N_2(u)\cap A_2|=e(A_2,B_1)$.
	Let $u$ be a vertex in $B_1$. Since $e(A_1,B_1)=0$, we have
$N_1(u)\subseteq B_1$.

For triangles of type $1$ containing $u$, its other two
vertices lie in $N_1(u)$ and $N_2(u)$, respectively.
The vertex in $N_2(u)$ belongs to either $A_2$ or $B_2$.
Hence
\[
\begin{aligned}
	t_1(u)
	&=e(N_1(u),N_2(u))\\
	&=e(N_2(u)\cap A_2,N_1(u))
	+e(N_2(u)\cap B_2,N_1(u))\\
	&=e(N_2(u)\cap A_2,N_1(u))+O(|B|).
\end{aligned}
\]

For triangles of type $2$ containing $u$, both other
vertices lie in $N_2(u)$.
Since $e(A_2,B_2)=0$, these two vertices must both belong
to $A_2$ or both belong to $B_2$.
Therefore,
Since $e(A_2,B_2)=0$, we have
\[
\begin{aligned}
	t_2(u)
	&=e(G[N_2(u)])\\
	&=e(G[N_2(u)\cap A_2])+e(G[N_2(u)\cap B_2])\\
	&=e(G[N_2(u)\cap A_2])+O(|B|).
\end{aligned}
\]

For triangles of type $3$ containing $u$, both other
vertices lie in $N_1(u)\subseteq B_1$.
By Theorem~\ref{thm:eg}, we obtain
\[
t_3(u)=e(N_1(u))
\le e(G[N(u)\cap B])
\le \frac{k-2}{2}|N(u)\cap B|
=O(|B|).
\]
Consequently,
\[
\begin{aligned}
	&t_2(u)+\frac12t_1(u)+\frac13t_3(u)\\
	&\qquad\le
	e(G[N_2(u)\cap A_2])
	+\frac12e(N_2(u)\cap A_2,N_1(u))+O(|B|).
\end{aligned}
\]
It remains to prove
$e(G[N_2(u)\cap A_2])+\dfrac12e(N_2(u)\cap A_2,N_1(u))\le \frac12\left\lfloor\frac{k-2}{2}\right\rfloor
|N_2(u)\cap A_2|$.
	
	Let $U$ consist of the vertices in $N_2(u)\cap A_2$
	having more than $\left\lfloor\frac{k-2}{2}\right\rfloor$
	neighbors in $N_1(u)$.
	The bipartite graph between $U$ and $N_1(u)$ is a
	$P_k$-free subgraph of $G[N(u)]$.
	By Theorem~\ref{thm:eg},
	\[
	\left(\left\lfloor\frac{k-2}{2}\right\rfloor+1\right)|U|
	\le e(U,N_1(u))
	\le\frac{k-2}{2}\bigl(|U|+|N_1(u)|\bigr).
	\]
	Since $\left\lfloor\frac{k-2}{2}\right\rfloor+1
	-\frac{k-2}{2}\ge\frac12$, we have
	$|U|\le(k-2)|N_1(u)|$.
	The upper bound on $e(U,N_1(u))$ then gives
	$|U|+e(U,N_1(u))=O(|N_1(u)|)$.
	
	From $G[N(u)]$, delete the vertices in $U\cup B_2$
	and all edges within $N_1(u)$.
	The resulting graph is $P_k$-free, with $N_1(u)$ independent.
	By the definition of $U$ and Claim~\ref{clm:normal-components},
	every vertex in $(N_2(u)\cap A_2)\setminus U$ has at most
	$\left\lfloor\frac{k-2}{2}\right\rfloor$ neighbors in each part.
By Lemma~\ref{lem:dou-peng-path},
\[
\begin{aligned}
	&2e\bigl(G[(N_2(u)\cap A_2)\setminus U]\bigr)
	+e\bigl((N_2(u)\cap A_2)\setminus U,N_1(u)\bigr)\\
	&\qquad\le
	\left\lfloor\frac{k-2}{2}\right\rfloor
	\bigl|(N_2(u)\cap A_2)\setminus U\bigr|
	+O(|N_1(u)|).
\end{aligned}
\]

We now add back the vertices of $U$ and their incident edges.
Every restored edge within $N_2(u)\cap A_2$ has an endpoint in $U$.
There are at most $\Delta(G[A_2])|U|$ such edges, each counted
twice in the first term. The second term increases by exactly
$e(U,N_1(u))$, since each edge from $U$ to $N_1(u)$ is counted once.
As $\Delta(G[A_2])$ is bounded and
$|U|+e(U,N_1(u))=O(|N_1(u)|)$, the total increase is
$O(|N_1(u)|)$. Hence
\[
\begin{aligned}
	&2e\bigl(G[N_2(u)\cap A_2]\bigr)
	+e(N_2(u)\cap A_2,N_1(u))\\
	&\qquad\le
	\left\lfloor\frac{k-2}{2}\right\rfloor
	|N_2(u)\cap A_2|+O(|N_1(u)|).
\end{aligned}
\]

The preceding triangle estimate bounds
$t_2(u)+\frac12t_1(u)+\frac13t_3(u)$ by half of this edge sum
plus $O(|B|)$. Since $N_1(u)\subseteq B$, substituting the
displayed bound gives \eqref{eq:str-exceptional-vertex}.
	
	A triangle of type $2$, $1$, or $3$ meeting $B_1$
	contains exactly one, two, or three vertices of $B_1$,
	respectively. Summing \eqref{eq:str-exceptional-vertex}
	over $u\in B_1$, we obtain
	\[
	\begin{aligned}
		t(B_1)
		&=\sum_{u\in B_1}
		\left(t_2(u)+\frac12t_1(u)+\frac13t_3(u)\right)\\
		&\le
		\frac12\left\lfloor\frac{k-2}{2}\right\rfloor e(A_2,B_1)
		+O(|B_1||B|).
	\end{aligned}
	\]
	This proves \eqref{eq:str-interface-charge} for $i=1$,
	and the case $i=2$ follows by symmetry.
\end{proof}

\begin{claim}\label{clm:normal-structure}
	$G[A_1]$ is $\left\lfloor\frac{k-2}{2}\right\rfloor$-regular
	and $P_k$-free, and $A_2$ is an independent set in $G$.
\end{claim}

\begin{proof}
	
We first count the triangles in $G[A_1\cup A_2]$ that have vertices
in both $A_1$ and $A_2$. Let $xy$ be an edge with $x\in A_1$ and
$y\in A_2$. Since $e(A_i,B_i)=0$ for $i=1,2$, the third vertex of
any triangle containing $xy$ lies in $A_1$ or $A_2$.  Hence, by Claim~\ref{clm:normal-degrees},
\[
t_1(xy)+t_2(xy)
\le \Delta(G[A_1])+\Delta(G[A_2])
=\left\lfloor\frac{k-2}{2}\right\rfloor.
\]

Each triangle under consideration has exactly two edges between
$A_1$ and $A_2$. Thus, summing over all $e(A_1,A_2)$ such edges
counts each triangle twice. The number of these triangles is therefore
\[
\frac12
\sum_{\substack{xy\in E(G)\\ x\in A_1,\;y\in A_2}}
\bigl(t_1(xy)+t_2(xy)\bigr)
\le \frac12\left\lfloor\frac{k-2}{2}\right\rfloor e(A_1,A_2).
\]
We next count the number of triangles in each induced subgraph $G[A_i]$.
Each vertex of $A_i$ lies in at most
$\binom{\Delta(G[A_i])}{2}$ triangles of $G[A_i]$, since the other
two vertices must be neighbors of that vertex in $A_i$.
Summing over $A_i$ counts each triangle three times. We therefore have
\[
t(G[A_1\cup A_2])
\le \frac12\left\lfloor\frac{k-2}{2}\right\rfloor e(A_1,A_2)
+\frac13\sum_{i=1}^{2}|A_i|\binom{\Delta(G[A_i])}{2}.
\]

Every remaining triangle contains at least a vertex in $B_1$ or $B_2$.
Applying Claim~\ref{clm:exceptional-triangles} to each set gives
\[
\begin{aligned}
	t(B)
	&\le t(B_1)+t(B_2)\\
	&\le \frac12\left\lfloor\frac{k-2}{2}\right\rfloor
	\bigl(e(A_2,B_1)+e(A_1,B_2)\bigr)+O(|B|^2),
\end{aligned}
\]

Since $t(G)=t(G[A_1\cup A_2])+t(B)$, we obtain

\begin{equation}\label{eq:str-triangle-upper}
	\begin{aligned}
		t(G)
		&= t(G[A_1\cup A_2])+t(B)\\
		&\le \frac12\left\lfloor\frac{k-2}{2}\right\rfloor e(A_1,A_2)
		+\frac13\sum_{i=1}^{2}|A_i|\binom{\Delta(G[A_i])}{2}\\
		&\quad
		+\frac12\left\lfloor\frac{k-2}{2}\right\rfloor
		\bigl(e(A_2,B_1)+e(A_1,B_2)\bigr)+O(|B|^2)\\
		&\le \frac12\left\lfloor\frac{k-2}{2}\right\rfloor e(V_1,V_2)
		+\frac13\sum_{i=1}^{2}|V_i|\binom{\Delta(G[A_i])}{2}\\
		&\quad
		+O\left(\frac{\left(\sum_{u\in V(G)}r(u)\right)^{3/2}}{n}\right).
	\end{aligned}
\end{equation}
	
 Since $\sum_{u\in V(G)}r(u)$ counts each missing edge between $V_1$
 and $V_2$ twice, we have
 \[
 e(V_1,V_2)=|V_1||V_2|-\frac12\sum_{u\in V(G)}r(u).
 \]
 Moreover, $\sum_{u\in V(G)}r(u)=o(n^2)$, so
 \[
 \frac{\left(\sum_{u\in V(G)}r(u)\right)^{3/2}}{n}
 =
 \sqrt{\frac{\sum_{u\in V(G)}r(u)}{n^2}}
 \sum_{u\in V(G)}r(u)
 =
 o(1)\sum_{u\in V(G)}r(u).
 \]
 Substituting the expression for $e(V_1,V_2)$ into
 \eqref{eq:str-triangle-upper} and collecting the terms involving
 $\sum_{u\in V(G)}r(u)$, we obtain
 \[
 \begin{aligned}
 	t(G)
 	&\le \frac12\left\lfloor\frac{k-2}{2}\right\rfloor |V_1||V_2|
 	+\frac13\sum_{i=1}^{2}|V_i|\binom{\Delta(G[A_i])}{2}\\
 	&\quad
 	+\left(-\frac14\left\lfloor\frac{k-2}{2}\right\rfloor+o(1)\right)
 	\sum_{u\in V(G)}r(u).
 \end{aligned}
 \]
 Since $k\ge4$ is fixed, the coefficient of $\sum_{u\in V(G)}r(u)$
 is at most $-\frac18\left\lfloor\frac{k-2}{2}\right\rfloor$
 for all sufficiently large $n$.

To estimate the terms involving the part sizes, let
$x=|V_1|-n/2$. Then $|V_1||V_2|=n^2/4-x^2$. Moreover, since
$\Delta(G[A_i])$ is bounded in terms of $k$, we have
\[
\frac13\sum_{i=1}^{2}|V_i|\binom{\Delta(G[A_i])}{2}
=\frac n6\sum_{i=1}^{2}\binom{\Delta(G[A_i])}{2}+O(|x|).
\]
The terms depending on $x$ have the form
$-\frac12\left\lfloor\frac{k-2}{2}\right\rfloor x^2+O(|x|)$
and hence are bounded above by a constant depending only on $k$.
By Claim~\ref{clm:normal-degrees},
\[
\sum_{i=1}^{2}\binom{\Delta(G[A_i])}{2}
=\binom{\left\lfloor\frac{k-2}{2}\right\rfloor}{2}
-\Delta(G[A_1])\Delta(G[A_2]).
\]
Substituting these estimates into the upper bound for $t(G)$ gives
\begin{equation}\label{eq:str-deficit-budget}
	\begin{aligned}
		t(G)
		&\le \frac{n^2}{8}\left\lfloor\frac{k-2}{2}\right\rfloor
		+\frac n6\binom{\left\lfloor\frac{k-2}{2}\right\rfloor}{2}\\
		&\quad
		-\frac18\left\lfloor\frac{k-2}{2}\right\rfloor
		\sum_{u\in V(G)}r(u)
		-\frac n6\Delta(G[A_1])\Delta(G[A_2])+O(1).
	\end{aligned}
\end{equation}
The deletion argument gives $t(G)\ge t(H_n)$, and the construction gives
\begin{equation}\label{eq:str-lower}
	t(H_n)
	=\frac{n^2}{8}\left\lfloor\frac{k-2}{2}\right\rfloor
	+\frac n6\binom{\left\lfloor\frac{k-2}{2}\right\rfloor}{2}
	+O(1).
\end{equation}
Subtracting \eqref{eq:str-lower} from \eqref{eq:str-deficit-budget},
we obtain
\[
\bigl(t(G)-t(H_n)\bigr)
+\frac18\left\lfloor\frac{k-2}{2}\right\rfloor\sum_{u\in V(G)}r(u)
+\frac n6\Delta(G[A_1])\Delta(G[A_2])
=O(1).
\]
All three terms are nonnegative, so each is $O(1)$.

We first show that no vertex was deleted. Otherwise, let $G_{n+1}$
be the graph immediately before the last deletion. At that stage
$t(G_{n+1})\ge t(H_{n+1})$, and the deleted vertex lies in fewer than
$\frac{n+1}{8}\left\lfloor\frac{k-2}{2}\right\rfloor$ triangles.
Consequently,
\[
\begin{aligned}
	t(G)-t(H_n)
	&> t(H_{n+1})-t(H_n)
	-\frac{n+1}{8}\left\lfloor\frac{k-2}{2}\right\rfloor\\
	&= \frac{n+1}{8}\left\lfloor\frac{k-2}{2}\right\rfloor+O(1),
\end{aligned}
\]
where the last equality follows from the formula for $t(H_n)$
in \eqref{eq:str-lower}. This contradicts $t(G)-t(H_n)=O(1)$
for sufficiently large $n$. Hence $G$ is the original extremal graph.

We also have $n\Delta(G[A_1])\Delta(G[A_2])=O(1)$. Since the product
of the two maximum degrees is a nonnegative integer, it is zero for
sufficiently large $n$. By Claim~\ref{clm:normal-degrees}, after
interchanging $A_1$ and $A_2$ if necessary, we obtain
\[
\Delta(G[A_1])=\left\lfloor\frac{k-2}{2}\right\rfloor,
\qquad
\Delta(G[A_2])=0.
\]
	
	It remains to prove that $G[A_1]$ is regular.
	Suppose that some $u\in A_1$ has
	$d_1(u)\le\left\lfloor\frac{k-2}{2}\right\rfloor-1$.
	By the choice of $A$, it has at least $n/3$ neighbors in $A_2$.
	For each such neighbor $y$, we have
	\[
	t_1(uy)+t_2(uy)
	\le d_1(u)
	\le\left\lfloor\frac{k-2}{2}\right\rfloor-1.
	\]
	The bound for triangles meeting both $A_1$ and $A_2$
	therefore decreases by at least $n/6$.
	Repeating the preceding count gives
	\eqref{eq:str-deficit-budget} with an additional term
	$-n/6$, contradicting \eqref{eq:str-lower}.
	Thus $G[A_1]$ is regular, and it is $P_k$-free by
	Claim~\ref{clm:normal-components}.
\end{proof}

\begin{claim}\label{clm:no-exceptions}
	$B_1=B_2=\varnothing$.
\end{claim}

\begin{proof}
	By the proof of Claim~\ref{clm:normal-structure},
	$\sum_{u\in V(G)} r(u)=O(1)$. We obtain
	\[
	|B|^2
	=O\left(\frac{\left(\sum_{u\in V(G)}r(u)\right)^{3/2}}{n}\right)
	=O(n^{-1}).
	\]
	Thus $|B|^2<1$ for all sufficiently large $n$, which forces
	$|B|=0$. Since $B=B_1\cup B_2$, both $B_1$ and $B_2$ are empty.
\end{proof}

By Claim~\ref{clm:no-exceptions}, $V_i=A_i$ for $i=1,2$.
By Claim~\ref{clm:normal-structure}, $G[A_1]$ is
$\left\lfloor\frac{k-2}{2}\right\rfloor$-regular and $P_k$-free,
and $A_2$ is an independent set in $G$.
Let $G'$ be obtained from $G$ by adding all missing edges between
$A_1$ and $A_2$. We show that $G'$ is $\widehat P_k$-free.
For each $y\in A_2$, the neighborhood of $y$ in $G'$ induces
$G[A_1]$, which is $P_k$-free. For each $u\in A_1$, its neighborhood
in $G'$ is $(N_G(u)\cap A_1)\cup A_2$. Since $A_2$ is independent,
no two consecutive vertices of a path in this neighborhood can both
lie in $A_2$. Hence every such path has order at most
\[
2|N_G(u)\cap A_1|+1
=2\left\lfloor\frac{k-2}{2}\right\rfloor+1<k.
\]
Thus every vertex neighborhood in $G'$ is $P_k$-free, and so $G'$
is $\widehat P_k$-free.
Suppose that $u\in A_1$ and $y\in A_2$ are nonadjacent in $G$.
Since $k\ge4$, the regularity of $G[A_1]$ gives a neighbor
$u'\in A_1$ of $u$. Then $uu'y$ is a new triangle in $G'$, so
$t(G')>t(G)$, contrary to the extremality of $G$. Hence every vertex
of $A_1$ is adjacent to every vertex of $A_2$.

\noindent\textit{Step 3. The exact triangle count.}
Each triangle of $G$ either lies in $G[A_1]$ or consists of an edge
of $G[A_1]$ and a vertex of $A_2$. Since $|A_2|=n-|A_1|$, we obtain
\begin{equation}\label{eq:join-count}
	t(G)=t(G[A_1])+|A_2|e(G[A_1])
	=t(G[A_1])+\frac12\left\lfloor\frac{k-2}{2}\right\rfloor
	|A_1|\bigl(n-|A_1|\bigr).
\end{equation}

Let
$
|A_1|=q\left\lfloor\frac{k}{2}\right\rfloor+s,
0\le s<\left\lfloor\frac{k}{2}\right\rfloor.
$
Applying Lemma~\ref{lem:regular-triangle-bound}\ref{itm:regular-triangle-upper}
to the $(\lfloor k/2\rfloor-1)$-regular graph $G[A_1]$ and substituting
the bound for $t(G[A_1])$ into \eqref{eq:join-count}, we obtain
\begin{equation}\label{eq:exact}
	\begin{aligned}
		t(G)
		&\le \frac12\left\lfloor\frac{k-2}{2}\right\rfloor
		|A_1|\bigl(n-|A_1|\bigr)\\
		&\quad+\frac{|A_1|}{6}\left\lfloor\frac{k-2}{2}\right\rfloor
		\left(\left\lfloor\frac{k-2}{2}\right\rfloor-1\right)
		-\frac{s}{6}\left(\left\lfloor\frac{k}{2}\right\rfloor^2-s^2\right).
	\end{aligned}
\end{equation}

We call the residue $s$ \emph{permitted} if some
$(\lfloor k/2\rfloor-1)$-regular graph on $q\lfloor k/2\rfloor+s$ vertices
attains the triangle bound in
Lemma~\ref{lem:regular-triangle-bound}\ref{itm:regular-triangle-upper}.
With $r=\lfloor k/2\rfloor-1$ in that lemma, this holds precisely when
$\lfloor k/2\rfloor+s$ is even or $s$ is an even integer satisfying
$3s\le 2\lfloor k/2\rfloor$.
For each permitted residue $s$, let $C$ be a triangle-free $s$-regular
graph on $\lfloor k/2\rfloor+s$ vertices~\cite{chen2026regular}.
Take the disjoint union of $q-1$ copies of $K_{\lfloor k/2\rfloor}$
and $\overline C$ as the regular part. Join every vertex of this part
to every vertex of an independent set of size $n-q\lfloor k/2\rfloor-s$.
The regular part attains equality in the lemma, so by \eqref{eq:join-count}
this construction attains \eqref{eq:exact} for these part sizes.

\begin{claim}\label{clm:regular-part}
	The residue $s$ is permitted. The graph $G[A_1]$ is the disjoint union
	of $q-1$ copies of $K_{\lfloor k/2\rfloor}$ and a component on
	$\lfloor k/2\rfloor+s$ vertices whose complement is $s$-regular and
	triangle-free. In particular, $G[A_1]\cong qK_{\lfloor k/2\rfloor}$
	when $s=0$.
\end{claim}

\begin{proof}
\textit{Part 1. The residue $s$ is permitted.}
Suppose that $s$ is not permitted.
Then $\lfloor k/2\rfloor+s$ is odd. If $\lfloor k/2\rfloor$ were even, the $(\lfloor k/2\rfloor-1)$-regular graph $G[A_1]$
would have odd degree and odd order $q\lfloor k/2\rfloor+s$, contrary to the handshaking
lemma. Thus $\lfloor k/2\rfloor$ is odd, $s$ is even, and $3s>2\lfloor k/2\rfloor$. The two neighboring
sizes $|A_1|-1$ and $|A_1|+1$ both have permitted residues. Indeed,
$s-1$ and $s+1$ are odd, with $s+1=\lfloor k/2\rfloor$ representing residue zero.
At each size the preceding construction attains~\eqref{eq:exact}, so
$t(G)$ is at least the average of the two triangle counts. Relative to
the bound at $|A_1|$, averaging decreases the quadratic term by $(\lfloor k/2\rfloor-1)/2$
and leaves the term linear in $|A_1|$ unchanged. The residue term
$(s^3-\lfloor k/2\rfloor^2s)/6$ increases by $s/2$, since
$\bigl((s-1)^3+(s+1)^3\bigr)/2=s^3+3s$.
This also holds at $s+1=\lfloor k/2\rfloor$, as the residue term vanishes at both $\lfloor k/2\rfloor$ and $0$.
Thus the average equals the bound in~\eqref{eq:exact} minus $(\lfloor k/2\rfloor-1-s)/2$.
Subtracting the common contribution of triangles meeting $A_2$
in~\eqref{eq:join-count} and~\eqref{eq:exact} gives
\begin{equation}\label{eq:regular-part-gap}
  0\le \frac{|A_1|}{3}\binom{\lfloor k/2\rfloor-1}{2}
  -\frac{s}{6}(\lfloor k/2\rfloor^2-s^2)-t(G[A_1])
  \le \frac{\lfloor k/2\rfloor-1-s}{2}.
\end{equation}

Every complete component of $G[A_1]$ is a copy of $K_{\lfloor k/2\rfloor}$, so $s>0$
forces at least one noncomplete component. Suppose there are two or more,
and choose one of them, $C$. Let $a$ and $b$ be the least nonnegative
residues of $n(C)$ and $|A_1|-n(C)$ modulo $\lfloor k/2\rfloor$, respectively.
If either residue were zero, the corresponding graph, $C$ or
$G[A_1\setminus V(C)]$, could be replaced by disjoint copies of $K_{\lfloor k/2\rfloor}$
on the same vertices. Since each graph contains a noncomplete component,
the equality case for residue zero in
Lemma~\ref{lem:regular-triangle-bound}\ref{itm:regular-triangle-upper}
shows that this replacement strictly increases the number of internal
triangles. The regular part remains $(\lfloor k/2\rfloor-1)$-regular and $P_k$-free, so
its join with $A_2$ is still $\widehat P_k$-free and has the same number
of triangles meeting $A_2$, contrary to extremality. Hence $a,b>0$.
For a $(\lfloor k/2\rfloor-1)$-regular graph $J$, let $x$ be the remainder
when $n(J)$ is divided by $\lfloor k/2\rfloor$.
Lemma~\ref{lem:regular-triangle-bound}\ref{itm:regular-triangle-upper} gives
\[
  t(J)\le \frac{n(J)}{3}\binom{\lfloor k/2\rfloor-1}{2}-R(x),
  \qquad R(x)=\frac{x}{6}\bigl(\lfloor k/2\rfloor^2-x^2\bigr).
\]
The remainders for $C$, $G[A_1\setminus V(C)]$, and $G[A_1]$ are
$a$, $b$, and $s$, respectively. Since $C$ is a component of $G[A_1]$,
adding the bounds for $C$ and $G[A_1\setminus V(C)]$ yields
\[
  t(G[A_1])\le \frac{|A_1|}{3}\binom{\lfloor k/2\rfloor-1}{2}-R(a)-R(b).
\]
Together with~\eqref{eq:regular-part-gap}, this gives
$R(a)+R(b)-R(s)\le (\lfloor k/2\rfloor-1-s)/2$.
If $a+b<\lfloor k/2\rfloor$, then $s=a+b$ and
\[
  R(a)+R(b)-R(s)=\frac{ab(a+b)}{2}\ge\frac{a+b}{2}.
\]
If $a+b\ge\lfloor k/2\rfloor$, then $s=a+b-\lfloor k/2\rfloor$ and
\[
  R(a)+R(b)-R(s)
  =\frac{(a+b)(\lfloor k/2\rfloor-a)(\lfloor k/2\rfloor-b)}{2}
  \ge\frac{a+b}{2}.
\]
Both inequalities follow from $1\le a,b<\lfloor k/2\rfloor$.
Since $a+b\ge s$ and $3s>2\lfloor k/2\rfloor$, we obtain
$R(a)+R(b)-R(s)\ge s/2>(\lfloor k/2\rfloor-1-s)/2$, a contradiction.
Thus $G[A_1]$ has a unique noncomplete component, which we denote by $C$.

We next determine $n(C)$. Suppose that $n(C)\ge2\lfloor k/2\rfloor+1$.
Then $C$ is connected and regular of degree $\lfloor k/2\rfloor-1\ge2$.
It is $P_{2\lfloor k/2\rfloor+1}$-free because $k\le2\lfloor k/2\rfloor+1$.
In case~(i) of Theorem~\ref{thm:nikiforov-yuan}, there is a set $X$ of
$\lfloor k/2\rfloor-1$ vertices such that $Y=V(C)\setminus X$ spans at most one edge.
Every vertex has degree $|X|$, and $|Y|\ge |X|+3$, so
\[
|X|^2\ge e_C(X,Y)=|X||Y|-2e(C[Y])
\ge |X|(|X|+3)-2>|X|^2.
\]
In each remaining case, $C$ has a cut vertex $x$ such that some component
of $C-x$ has at most $\lfloor k/2\rfloor-1$ vertices. Regularity forces that component
to have exactly $\lfloor k/2\rfloor-1$ vertices, all adjacent to $x$. This leaves $x$
with no neighbor in any other component of $C-x$, a contradiction.
It follows that $\lfloor k/2\rfloor\le n(C)\le2\lfloor k/2\rfloor$, where the lower bound follows from
regularity. All other components have order $\lfloor k/2\rfloor$, so $n(C)\equiv s\pmod{\lfloor k/2\rfloor}$.
As $0<s<\lfloor k/2\rfloor$, we obtain $n(C)=\lfloor k/2\rfloor+s$.

Let $D=\overline C$. Then $D$ is $s$-regular and has odd order $\lfloor k/2\rfloor+s$.
Applying Lemma~\ref{lem:regular-triangle-bound}\ref{itm:regular-complement}
to $C$ and adding the triangles in the $q-1$ copies of $K_{\lfloor k/2\rfloor}$ gives
\[
t(D)=\frac{|A_1|}{3}\binom{\lfloor k/2\rfloor-1}{2}-\frac{s}{6}(\lfloor k/2\rfloor^2-s^2)-t(G[A_1])
\le \frac{\lfloor k/2\rfloor-1-s}{2},
\]
where the inequality follows from~\eqref{eq:regular-part-gap}.
Since $s$ is even and $3s>2\lfloor k/2\rfloor$ gives $5s>2n(D)$,
Lemma~\ref{lem:regular-triangle-bound}\ref{itm:regular-triangle-free}
implies that $D$ contains a triangle $Q$. For each vertex
$z$ outside $Q$, let $d_Q(z)=|N_D(z)\cap V(Q)|$. The number of triangles
containing $z$ and an edge of $Q$ is $\binom{d_Q(z)}{2}\ge d_Q(z)-1$.
Exactly $3(s-2)$ edges leave $Q$. Summing over $z$ and counting $Q$
itself therefore gives
\[
t(D)\ge 1+3(s-2)-(n(D)-3)=2s-\lfloor k/2\rfloor-2\ge \lfloor k/2\rfloor-s>\frac{\lfloor k/2\rfloor-1-s}{2},
\]
where $2s-\lfloor k/2\rfloor-2\ge \lfloor k/2\rfloor-s$ follows from $3s\ge2\lfloor k/2\rfloor+2$, since $3s$ and $2\lfloor k/2\rfloor$
are even. This contradicts the upper bound on $t(D)$ and proves that
$s$ is permitted.

\noindent\textit{Part 2. The component structure of $G[A_1]$.}
Since $s$ is permitted, the construction preceding the claim gives a
$\widehat P_k$-free graph with the same part sizes as $G$ that attains the
bound in~\eqref{eq:exact}. By extremality, $G$ also attains this bound.
By~\eqref{eq:join-count}, the two graphs have the same number of triangles
meeting the independent part. Hence $G[A_1]$ attains the bound in
Lemma~\ref{lem:regular-triangle-bound}\ref{itm:regular-triangle-upper}.
By the equality cases in that lemma, $G[A_1]\cong qK_{\lfloor k/2\rfloor}$
if $s=0$. If $s>0$, then $G[A_1]$ is the disjoint union of $q-1$ copies
of $K_{\lfloor k/2\rfloor}$ and $\overline C$, where $C$ is a triangle-free
$s$-regular graph on $\lfloor k/2\rfloor+s$ vertices.
Each component of $\overline C$ has at least $\lfloor k/2\rfloor$ vertices
because $\overline C$ is $(\lfloor k/2\rfloor-1)$-regular.
Since $\lfloor k/2\rfloor+s<2\lfloor k/2\rfloor$, $\overline C$ is connected.
\end{proof}

Recall that $n=2\ell\lfloor k/2\rfloor+r$, where $0\le r<2\lfloor k/2\rfloor$.
For each integer $i\ge1$, we compare regular parts of order
$a=i\lfloor k/2\rfloor+j\le n$ for $0\le j\le\lfloor k/2\rfloor$.
We call $j$ permitted if the residue $s=a\bmod\lfloor k/2\rfloor$ is permitted.
Here $s=j$ except at $j=\lfloor k/2\rfloor$, which represents the next
multiple $a=(i+1)\lfloor k/2\rfloor$ and hence has residue $s=0$.
For each permitted $j$, the construction preceding Claim~\ref{clm:regular-part}
gives an $n$-vertex $\widehat P_k$-free graph that attains the bound
in~\eqref{eq:exact} with $|A_1|=a$ and $|A_2|=n-a$.

\begin{claim}\label{clm:part-interval}
The number of vertices in the regular part $A_1$ satisfies
\[
  \ell\lfloor k/2\rfloor \le |A_1|
  \le \ell\lfloor k/2\rfloor+\min\{r,\lfloor k/2\rfloor\}.
\]
\end{claim}

\begin{proof}
Suppose that $|A_1|<\ell\lfloor k/2\rfloor$. Consider the
$\widehat P_k$-free construction with regular part $\ell K_{\lfloor k/2\rfloor}$.
In $G[A_1]$, each vertex lies in at most $\binom{\lfloor k/2\rfloor-1}{2}$
triangles, and in $\ell K_{\lfloor k/2\rfloor}$ each vertex attains this bound.
The regular part of the construction has more vertices and hence contains
at least as many triangles as $G[A_1]$. By~\eqref{eq:join-count}, the number
of triangles meeting the independent part is strictly increasing in the
order of the regular part up to $n/2$. Since
$|A_1|<\ell\lfloor k/2\rfloor\le n/2$, the construction has more triangles
than $G$, contradicting the extremality of $G$.

Let $i\ge1$. For each permitted $j$ with $0\le j\le\lfloor k/2\rfloor$
and $i\lfloor k/2\rfloor+j\le n$, let
\[
\begin{aligned}
  F_i(j)
  &=\frac{\lfloor(k-2)/2\rfloor}{2}
    \bigl(i\lfloor k/2\rfloor+j\bigr)\bigl(n-i\lfloor k/2\rfloor-j\bigr)\\
  &\quad+\frac{i\lfloor k/2\rfloor+j}{3}\binom{\lfloor(k-2)/2\rfloor}{2}
    -\frac{j}{6}\bigl(\lfloor k/2\rfloor^2-j^2\bigr).
\end{aligned}
\]
By~\eqref{eq:exact}, $F_i(j)$ is the number of triangles in the construction
with regular part of order $i\lfloor k/2\rfloor+j$. At $j=\lfloor k/2\rfloor$,
the last term vanishes, as it does for residue zero.
Let $u<v$ be consecutive such values of $j$. If $v-u\ge3$, then one of
$u+1$ and $u+2$ has the same parity as $\lfloor k/2\rfloor$ and is
therefore a permitted value strictly between $u$ and $v$.
Thus $v-u\in\{1,2\}$. Using $(v-u)^2=3(v-u)-2$ in the difference
$F_i(v)-F_i(u)$, we obtain
\begin{equation}\label{eq:next-order}
  F_i(v)-F_i(u)=\frac{v-u}{2}
  \left[
    \left\lfloor\frac{k-2}{2}\right\rfloor
    \bigl(n-2i\lfloor k/2\rfloor-v\bigr)
    -\bigl(\lfloor k/2\rfloor-v\bigr)(u+1)
  \right].
\end{equation}

For the upper bound, suppose that $|A_1|>\ell\lfloor k/2\rfloor$.
Choose $i\ge\ell$ and $1\le v\le\lfloor k/2\rfloor$ so that
$|A_1|=i\lfloor k/2\rfloor+v$. By Claim~\ref{clm:regular-part},
$v$ is permitted and $t(G)=F_i(v)$. Since $0$ is permitted, there is
a largest permitted integer $u<v$. The construction for $u$ is
$\widehat P_k$-free, so the extremality of $G$ gives $F_i(u)\le F_i(v)$.
As $v-u>0$, \eqref{eq:next-order} now gives
\[
  \lfloor (k-2)/2\rfloor\bigl(n-2i\lfloor k/2\rfloor-v\bigr)
  \ge (\lfloor k/2\rfloor-v)(u+1)\ge0.
\]
Since $k\ge4$, it follows that $2i\lfloor k/2\rfloor+v\le n$.
Using $n=2\ell\lfloor k/2\rfloor+r$, we obtain
\[
  2(i-\ell)\lfloor k/2\rfloor+v\le r<2\lfloor k/2\rfloor.
\]
If $i\ge\ell+1$, the left-hand side is at least $2\lfloor k/2\rfloor+1>r$.
Hence $i=\ell$, and the inequality reduces to $v\le r$.
Since $v\le\lfloor k/2\rfloor$, we conclude that
\[
  |A_1|=\ell\lfloor k/2\rfloor+v
  \le \ell\lfloor k/2\rfloor+\min\{r,\lfloor k/2\rfloor\}.
\]
\end{proof}

\begin{claim}\label{clm:optimal-order}
For each integer $k\ge 4$, let $r=n\bmod\bigl(2\lfloor k/2\rfloor\bigr)$
and let $j$ be given by~\eqref{eq:def-j}.
Then $F_\ell(u)\le F_\ell(j)$ for every permitted integer $u$ with
$0\le u\le\min\{r,\lfloor k/2\rfloor\}$.
\end{claim}
\begin{proof}
Let $u<v$ be consecutive permitted values of $j$ in the interval
$[0,\min\{r,\lfloor k/2\rfloor\}]$.
We first compare $F_\ell(u)$ and $F_\ell(v)$ in two ranges of $r$
that apply to every $k\ge 4$.
If $r\ge\lfloor k/2\rfloor$, substituting $i=\ell$ and
$n=2\ell\lfloor k/2\rfloor+r$ into~\eqref{eq:next-order} gives
\[
 \frac{2\bigl(F_\ell(v)-F_\ell(u)\bigr)}{v-u}
 =
 \lfloor(k-2)/2\rfloor(r-\lfloor k/2\rfloor)
 +(\lfloor k/2\rfloor-v)(\lfloor k/2\rfloor-u-2).
\]
The first term on the right is nonnegative. The product vanishes when
$v=\lfloor k/2\rfloor$ and is nonnegative otherwise, since then
$u\le\lfloor k/2\rfloor-2$. Thus
$F_\ell(v)\ge F_\ell(u)$ for each successive pair, and the largest
choice $j=\lfloor k/2\rfloor$ maximizes the count.

Suppose $r<\lfloor k/2\rfloor$ and $r\le2$. For any consecutive permitted
integers $u<v\le r$, either $v=1$ or $v=2$. If $v=1$, then $u=0$ and
\eqref{eq:next-order} gives $F_\ell(1)-F_\ell(0)=\tfrac12\lfloor(k-2)/2\rfloor(r-2)\le0$.
If $v=2$, then $r=2$, so
\[
 F_\ell(2)-F_\ell(u)
 =-\frac{2-u}{2}(\lfloor k/2\rfloor-2)(u+1)\le0.
\]
Thus $F_\ell$ is nonincreasing over the permitted integers in $[0,r]$,
and $j=0$ maximizes the count.

\noindent\textit{Case 1. $4\le k\le 7$.}
Then $\lfloor k/2\rfloor\in\{2,3\}$. If $0\le r<\lfloor k/2\rfloor$,
then $r\le 2$, so $j=0$ maximizes the count. If
$\lfloor k/2\rfloor\le r<2\lfloor k/2\rfloor$, the maximum is attained
at $j=\lfloor k/2\rfloor$. This proves the first two cases of~\eqref{eq:def-j}.

\noindent\textit{Case 2. $k\ge 8$.}
Now $\lfloor k/2\rfloor\ge 4$. The preceding comparisons give $j=0$ for
$r\in\{0,1,2\}$ and $j=\lfloor k/2\rfloor$ for
$\lfloor k/2\rfloor\le r<2\lfloor k/2\rfloor$.
It remains to consider $3\le r<\lfloor k/2\rfloor$. Let
$x=\lfloor k/2\rfloor-1-\sqrt{(\lfloor k/2\rfloor-1)(\lfloor k/2\rfloor-r)}$.
Let $m=(u+v)/2$. By~\eqref{eq:next-order} with $i=\ell$,
$F_\ell(v)\ge F_\ell(u)$ if and only if
\[
  (\lfloor k/2\rfloor-v)(\lfloor k/2\rfloor-u-2)
  \ge (\lfloor k/2\rfloor-1)(\lfloor k/2\rfloor-r).
\]
The two factors on the left are equal if $v-u=2$ and differ by one if
$v-u=1$. Their mean is $\lfloor k/2\rfloor-1-m$, so their product is
$\bigl\lfloor(\lfloor k/2\rfloor-1-m)^2\bigr\rfloor$. Since the right-hand
side is an integer, we may compare it directly with the square.
As $m\le r\le\lfloor k/2\rfloor-1$, taking square roots gives
\[
  F_\ell(v)\ge F_\ell(u)
  \quad\Longleftrightarrow\quad m\le x
  \quad\Longleftrightarrow\quad |v-x|\le |u-x|.
\]
Thus $F_\ell$ attains its maximum at the permitted integer nearest to $x$,
choosing the larger integer in case of a tie.

Since $0<\lfloor k/2\rfloor-r<\lfloor k/2\rfloor-1$, the definition of $x$
gives $0<x<r-1$. Hence rounding $x$ to the nearest integer of either parity
gives a value in $[0,r]$. If $\lfloor k/2\rfloor$ is even, exactly the
even integers in this interval are permitted, so we take
$j=2\lfloor(x+1)/2\rfloor$.
Suppose that $\lfloor k/2\rfloor$ is odd, and let
$j_0=\lfloor x+1/2\rfloor$ be the nearest integer to $x$ with the same
tie convention. All odd integers in $[0,r]$ are permitted, and an even
integer there is permitted precisely when it is at most $2\lfloor k/2\rfloor/3$.
If $3j_0\le 2\lfloor k/2\rfloor$, we may therefore take $j=j_0$.
If $3j_0>2\lfloor k/2\rfloor$, then either $j_0$ is odd or it is an
excluded even integer with two permitted odd neighbors. In both cases
the nearest odd integer, $j=2\lfloor x/2\rfloor+1$, maximizes $F_\ell$.
\end{proof}

By Claims~\ref{clm:part-interval} and~\ref{clm:optimal-order}, the extremal
graph $G$ satisfies $t(G)\le F_\ell(j)=t(H_n)$ for the value of $j$ in
Theorem~\ref{thm:main}. Since $H_n$ is $\widehat P_k$-free by
Lemma~\ref{lem:hn-free}, we conclude that $\ex(n,K_3,\widehat P_k)=t(H_n)$.
Substituting the expression for $t(H_n)$ gives~\eqref{eq:construction-count},
completing the proof of Theorem~\ref{thm:main}.
\end{proof}

\begingroup
\renewcommand{\baselinestretch}{1.0}\selectfont
\setlength{\bibsep}{4pt}

\endgroup


\begin{thebibliography}{99}

\bibitem{alon2016many}
N.~Alon, C.~Shikhelman,
Many {$T$} copies in {$H$}-free graphs,
J. Combin. Theory Ser. B 121 (2016) \mbox{146--172}.

\bibitem{chakraborti2024paths}
D.~Chakraborti, D.~Q.~Chen,
Exact results on generalized Erd\H{o}s--Gallai problems,
European J. Combin. 120 (2024) 103955.

\bibitem{chen2026regular}
Y.~H.~Chen, S.~C.~Gong, C.~Lu, Z.~Tu, L.~T.~Yuan,
The maximum number of triangles in regular graphs,
Preprint (2026), \href{https://arxiv.org/abs/2610.39461v1}{arXiv:2610.39461v1}.

\bibitem{dou2026paths}
C.~Dou, X.~Peng,
Counting triangles in graphs without suspensions of paths,
Preprint (2026),
\href{https://arxiv.org/abs/2610.17839v1}{arXiv:2610.17839v1}.

\bibitem{erdos1959paths}
P.~Erd{\H{o}}s, T.~Gallai,
On maximal paths and circuits of graphs,
Acta Math. Acad. Sci. Hungar. 10 (1959) \mbox{337--356}.

\bibitem{gerbner2022P4}
D.~Gerbner,
A note on the number of triangles in graphs without the suspension of a path on four vertices,
Discrete Math. Lett. 10 (2022) \mbox{32--34}.

\bibitem{gerbnerpalmer2025survey}
D.~Gerbner, C.~Palmer,
Survey of generalized Tur\'an problems---counting subgraphs,
Electron. J. Combin. (2026), Dynamic Survey DS27.

\bibitem{gishboliner2020generalized}
L.~Gishboliner, A.~Shapira,
A generalized Tur\'an problem and its applications,
Int. Math. Res. Not. IMRN (2020), no.~11, \mbox{3417--3452}.

\bibitem{gyori2012odd}
E.~Gy\H{o}ri, H.~Li,
The maximum number of triangles in $C_{2k+1}$-free graphs,
Combin. Probab. Comput. 21 (2012) \mbox{187--191}.

\bibitem{hei2026P5}
D.~Hei, X.~Hou, Y.~Ma,
The generalized {T}ur{\'a}n number for {$K_3$} in graphs without suspensions of a path on five vertices,
Discrete Math. 349 (2026) 115158.

\bibitem{luo2018cliques}
R.~Luo,
The maximum number of cliques in graphs without long cycles,
J. Combin. Theory Ser. B 128 (2018) \mbox{219--226}.

\bibitem{lv2024triangles}
Z.~Lv, Z.~He, M.~Lu,
Many triangles in $C_5$-free graphs,
Adv. Appl. Math. 159 (2024) 102740.

\bibitem{mubayi2023suspensions}
D.~Mubayi, S.~Mukherjee,
Triangles in graphs without bipartite suspensions,
Discrete Math. 346 (2023) 113355.

\bibitem{mukherjee2024P4}
S.~Mukherjee,
Exact generalized {T}ur{\'a}n number for {$K_3$} versus suspension of {$P_4$},
Discrete Math. 347 (2024) 113866.

\bibitem{nikiforov2014paths}
V.~Nikiforov, X.~Yuan,
Maxima of the $Q$-index: graphs without long paths,
Electron. J. Linear Algebra 27 (2014) \mbox{504--514}.

\bibitem{ruzsa1978}
I.~Z.~Ruzsa, E.~Szemer\'edi,
Triple systems with no six points carrying three triangles,
in: A.~Hajnal, V.~T.~S\'os (Eds.),
Combinatorics (Proc. Fifth Hungarian Colloq., Keszthely, 1976), Vol.~II,
Colloq. Math. Soc. J\'anos Bolyai 18, North-Holland, Amsterdam, 1978, pp.~\mbox{939--945}.

\bibitem{simonovits1968stability}
M.~Simonovits,
A method for solving extremal problems in graph theory, stability problems,
in: P.~Erd\H{o}s, G.~Katona (Eds.),
Theory of Graphs (Proc. Colloq., Tihany, 1966),
Academic Press, New York, 1968, pp.~\mbox{279--319}.

\bibitem{zhu2023friendship}
X.~Zhu, Y.~Chen, D.~Gerbner, E.~Gy\H{o}ri, H.~Hama Karim,
The maximum number of triangles in $F_k$-free graphs,
European J. Combin. 114 (2023) 103793.


\end{thebibliography}
\end{document}